\documentclass[11pt]{article}
\usepackage[margin=1in]{geometry}
\usepackage[T1]{fontenc}
\usepackage[utf8]{inputenc}
\usepackage{lmodern}
\usepackage{amsmath,amssymb,amsthm,mathtools,url}
\usepackage{microtype}
\usepackage{xcolor}
\usepackage{hyperref}
\usepackage[nameinlink,noabbrev]{cleveref}
\usepackage{enumitem}
\usepackage{thmtools}
\usepackage{graphicx}

\hypersetup{
  colorlinks=true,
  linkcolor=blue!50!black,
  citecolor=blue!50!black,
  urlcolor=blue!50!black
}

\theoremstyle{plain}
      \newtheorem{theorem}{Theorem}[section]
      \newtheorem{lemma}[theorem]{Lemma}
      \newtheorem{claim}[theorem]{Claim}
      
      \newtheorem{observation}[theorem]{Observation}
      \newtheorem{corollary}[theorem]{Corollary}

\newtheorem*{pachsharirrepeat}{Theorem~\ref{thm:pachsharir}}
\newtheorem*{cuttingrepeat}{Theorem~\ref{thm:cutting}}

\newtheorem*{pseudosegmentcuttingrepeat}
{Theorem~\ref{thm:pseudosegmentcutting}}

\theoremstyle{remark}

\newcommand{\cro}{\text{cr}}

\title{Planar \(r\)-divisions with boundary control and applications}
\author{Andrew Suk, Su Zhou}
\date{}

\begin{document}

\author{Andrew Suk\thanks{Department of Mathematics, University of California at San Diego, La Jolla, CA, 92093 USA. Supported by NSF grant DMS-2246847. Email: {\tt asuk@ucsd.edu}.}  \and Su Zhou\thanks{Department of Mathematics, University of California at San Diego, La Jolla, CA, 92093 USA. Supported by NSF grant DMS-2246847. Email: {\tt suzhou@ucsd.edu}.} }

\maketitle

\begin{abstract}
We prove the following multicolor extension of
the planar $r$-division theorem. Let $G$ be a
2-connected plane multigraph on $N\geq 3$
vertices such that every face has size at most $3$,
and let $Q_1,\ldots,Q_k\subseteq V(G)$. For any \(\rho_1,\ldots,\rho_k\geq 1\) and every sufficiently large \(r\le N\), there is a division of \(G\) into $
O_k\!\left(N/r+\sum_{i=1}^k(|Q_i|/\rho_i)\right)$
regions, each with \(O_k(r)\) vertices, \(O_k(\sqrt r)\) boundary vertices, and \(O_k(1)\) holes. Moreover, every region contains \(O_k(\rho_i)\) vertices of \(Q_i\), at most \(O_k(\sqrt{\rho_i})\) of which lie on its boundary, for every \(i\in\{1,\ldots,k\}\). The main ingredient is a simple-cycle separator theorem in which the separating cycle has length \(O_k(\sqrt N)\) and contains only \(O_k(\sqrt{|Q_i|})\) vertices from each prescribed set \(Q_i\).

We give several applications of our $r$-division theorem
in discrete and computational geometry. In particular, we establish an intersection-sensitive cutting lemma for general curves in the plane, with additional control over prescribed point sets. We also establish
a generalized crossing lemma for multigraphs under a
local sparsity condition, extending the results of Pach,
Spencer, and T\'oth and of Chen and Ma. We give a new proof of the Pach--Sharir incidence
bound. We also show that $n$ pseudo-circles or
pseudo-parabolas with $X$ crossings can
be cut into $O(n+\sqrt{nX})$ pseudo-segments, answering
a question of Marcus and Tardos and yielding new
intersection-sensitive incidence bounds for points
and pseudo-circles.

\end{abstract}

\section{Introduction}

The classical 1979 theorem of Lipton and Tarjan~\cite{LiptonTarjan1979}, known as the planar separator theorem, states that every planar graph on $n$ vertices has a set of $O(\sqrt{n})$ vertices whose removal separates the graph into two reasonably balanced parts. This result has played a fundamental role in the design of efficient algorithms for planar graphs and has inspired several important variants and extensions, including Miller’s simple-cycle separator theorem~\cite{Miller1986}, the excluded-minor separator theorem of Alon, Seymour, and Thomas~\cite{AlonSeymourThomas1990}, and the shallow-minor separator theorem of Plotkin, Rao, and Smith~\cite{PlotkinRaoSmith1994}.

A particularly useful application of planar separators is the construction of \(r\)-divisions.  Let $G$ be a planar graph embedded in the plane.  A \emph{division} $\mathcal R = \{R_1,\ldots, R_m\}$ of \(G\) is a collection of connected edge-induced subgraphs $R_i$ embedded in the plane, called \emph{regions}, such that every edge of $G$ belongs to at least one region in $\mathcal R$.  A vertex belonging to more than one region in $\mathcal R$ is called a \emph{boundary vertex}, and a \emph{hole} of a region $R_i$ is a face of $R_i$ that is not a face of \(G\).

A division $\mathcal R$ of an $N$-vertex plane graph $G$ is
called an \emph{$r$-division} if it consists of $O(N/r)$
regions, each containing $O(r)$ vertices and $O(\sqrt r)$
boundary vertices. In 1987, Frederickson~\cite{Fre87}
established the existence of $r$-divisions for planar graphs,
without requiring the regions to be connected. The notion of
$r$-divisions with a constant number of holes per region was
subsequently considered by Klein and Subramanian~\cite{KS}.
For 2-connected triangulated plane graphs, Klein, Mozes, and
Sommer~\cite{KMS13} gave a linear-time algorithm for computing
$r$-divisions with a constant number of holes per region.

In many applications, one is given a planar graph \(G\) embedded in the plane, together with a prescribed set of ``important'' vertices \(Q \subseteq V(G)\), and seeks a division \(\mathcal R\) such that each region \(R \in \mathcal R\) has the properties above and contains only a small number of vertices from \(Q\). In~\cite{SZ1,SZ2}, we proved the existence of such divisions and gave several applications to incidence geometry and to intersection graphs of curves in the plane. However, a significant limitation of these results is that they provide no control over the distribution of \(Q\) along the region boundaries.  That is, every vertex of \(Q\) may be a boundary vertex, and, for some region \(R \in \mathcal R\), every boundary vertex of \(R\) may belong to \(Q\). Our main theorem overcomes this issue.

 \begin{theorem}
\label{main}
Let \(k\) be a positive integer, and let \(G\)
be a 2-connected plane multigraph on \(N\geq 3\)
vertices such that every face has size at most $3$.
Let \(Q_1,\ldots,Q_k\subseteq V(G)\), and let
\(\rho_1,\ldots,\rho_k\geq 1\). For every sufficiently large \(r\leq N\), there exists a division \(\mathcal R\) of \(G\) such that
\[
|\mathcal R|
=
O_k\!\left(
\frac{N}{r}
+
\sum_{i=1}^{k}\frac{|Q_i|}{\rho_i}
\right),
\]
and every region in \(\mathcal R\) has \(O_k(r)\) vertices, \(O_k(\sqrt r)\) boundary vertices, and \(O_k(1)\) holes. Moreover, each such region contains at most \(O_k(\rho_i)\) vertices of \(Q_i\) and at most \(O_k(\sqrt{\rho_i})\) vertices of $Q_i$ on its boundary, for every \(i=1,\ldots,k\).
\end{theorem}

We give several applications of Theorem~\ref{main}
to problems in discrete and computational geometry, including an intersection-sensitive cutting lemma
for general curves in the plane.  We also establish a generalized
crossing lemma for multigraphs, extending the results
of Pach, Spencer, and T\'oth and of Chen and Ma.
Finally, we apply Theorem~\ref{main} to incidence
geometry, giving a new proof of the Pach--Sharir
incidence bound and resolving a question of Marcus
and Tardos concerning intersection-sensitive bounds
for cutting curves into pseudo-segments. The latter
yields a new intersection-sensitive incidence bound
for points and pseudo-circles.

Unless stated otherwise, we assume throughout the paper
that all curves are simple Jordan arcs and that no two
curves are tangent. Each common point of two distinct
curves counts as a \emph{crossing} between them.
Thus, a point common to $s$ curves accounts for
$\binom{s}{2}$ crossings.
A family of curves is called \emph{$t$-intersecting}
if any two distinct members have at most $t$ points
in common. A $1$-intersecting family is called a family
of \emph{pseudo-segments}.
A family $\mathcal C$ of curves is in \emph{general
position} if no three members have a point in common.
Given a set $P$ of points, we say that $P\cup\mathcal C$
is in \emph{general position} if, in addition, no point of $P$
lies on a curve in $\mathcal C$.

\subsection{A cutting lemma for general curves}

Motivated by problems in geometric range searching,
Chazelle and Friedman~\cite{ChazelleFriedman} and
Matou\v{s}ek~\cite{MatousekCutting} developed the theory
of cuttings, which has become one of the most
useful tools in discrete and computational geometry (see, e.g.,~\cite{BC98,ChazelleHull,BS95,Ber21,MatousekRange}).
A \emph{$(1/k)$-cutting} for a collection of $n$ lines is a
subdivision of the plane into geometric regions,\footnote{In the
context of cuttings, \emph{regions} are subsets of the plane
rather than connected edge-induced subgraphs.} such that the interior of each such region meets at most $n/k$ lines.
They proved that such a cutting exists with $O(k^2)$
regions. This result was later extended to $x$-monotone
curves with bounded pairwise intersections by
Har-Peled~\cite{HarPeledCuttings}.
Using polynomial partitioning, Guth~\cite{Guth2015}
obtained an analogous result for algebraic curves
of bounded degree.

Cutting lemmas have also found numerous applications in extremal
combinatorics, particularly in establishing extremal
results for semi-algebraic graphs and
hypergraphs~\cite{FPSSZ17,FPS1,FPS2}.
In discrete geometry, they have been used to derive incidence
bounds for bounded-degree algebraic curves~\cite{SharirZahl},
to obtain nearly tight bounds on the number of intersection
graphs of $x$-monotone pseudo-segments~\cite{FPS4}, and to establish
Ramsey-type results for intersection graphs of curves
with bounded pairwise intersections~\cite{FPS3,HMST}.

Using Theorem~\ref{main}, we establish an intersection-sensitive
cutting lemma for general curves in the plane. Here, we impose
no restrictions on the geometric complexity of the curves or
on the number of intersections between any particular pair
of curves. Our cutting lemma also takes into account the
multiplicity with which a curve meets a region. Given a set
$\Delta\subseteq\mathbb R^2$ and a curve $\gamma$ in the plane,
the \emph{intersection multiplicity} of $\gamma$ with $\Delta$
is the number of connected components of $\gamma\cap\Delta$,
and the \emph{nontrivial intersection multiplicity} counts those components that do not consist of a single point.
For a collection $\mathcal C$ of curves, the \emph{total
multiplicity} and \emph{total nontrivial multiplicity} with
$\Delta$ are obtained by summing these quantities over all
$\gamma\in\mathcal C$.

\begin{theorem}\label{thm:cutting}
Let $\mathcal C$ be a collection of $n$ curves in the plane
with $X$ crossings. Then for every $1\leq k<n$, the plane
can be subdivided into $z=O(k+k^2X/n^2)$ closed connected
regions $\Delta_1,\ldots,\Delta_z$ with pairwise disjoint
interiors, such that each $\Delta_i$ intersects $\mathcal C$
with total nontrivial multiplicity at most $n/k$.
Moreover, each $\Delta_i$ has $O(1)$ complementary components.
If in addition $\mathcal C$ is in general position, then each $\Delta_i$
intersects $\mathcal C$ with total multiplicity at most $2n/k$.
\end{theorem}

\noindent In particular, if $X=O(n^2)$, then the subdivision
consists of $O(k^2)$ regions.  Interestingly, if we replace the total nontrivial multiplicity condition on $\Delta_i$ above with a bound on the total multiplicity in its interior, then a subdivision into only $12$ regions suffices. See the concluding remarks for details.

In Section~\ref{sec:cut}, we prove our cutting lemma and strengthen it by simultaneously controlling the number of points from several prescribed point sets in each region. We also establish analogues of classical results on partitions and spanning trees with low crossing numbers for $t$-intersecting curves.

\subsection{A generalized crossing lemma}
A \emph{drawing} of a graph $G$ in the plane represents
the vertices of $G$ by distinct points and its edges
by simple Jordan arcs joining the corresponding
endpoints. No edge passes through a vertex other
than its endpoints, no two edges are tangent, and
no three edges cross at a common point.
The \emph{crossing number} $\cro(G)$ of $G$ is the
minimum number of edge crossings over all such
drawings of $G$.

The classical crossing lemma, proved independently
by Ajtai, Chv\'atal, Newborn, and Szemer\'edi~\cite{ACNS82}
and Leighton~\cite{Leighton83}, states that every simple
graph with $n$ vertices and $e\geq 4n$ edges has crossing
number $\Omega(e^3/n^2)$. This result has become one
of the most powerful tools in discrete geometry,
with applications to incidence geometry, the unit
distance problem~\cite{Sz}, bounds on the number of
planar $k$-sets~\cite{Dey98}, and the sum-product
problem in additive combinatorics~\cite{Ele97}.

Motivated by a question of Simonovits on whether
the crossing lemma can be strengthened for sparse
graphs, Pach, Spencer, and T\'oth~\cite{PST00}
proved that if every subgraph $H\subseteq G$
satisfies $e(H)\le C\,v(H)^{1+\alpha}$,
for fixed constants $C,\alpha>0$, then
$\cro(G)=\Omega_{C,\alpha}\left(
\frac{e^{2+1/\alpha}}{n^{1+1/\alpha}}
\right),$ provided $e\ge \Omega_{C,\alpha}(n\log^2 n)$.
They conjectured that the same bound holds
under the weaker assumption $e\ge \Omega_{C,\alpha}(n)$,
and established this for certain classes of
graphs, including $C_4$-free and $C_6$-free
graphs. This conjecture was recently proved
by Chen and Ma~\cite{ChenMa25}.

As another application of Theorem~\ref{main},
we establish a generalized crossing lemma
for loopless multigraphs. Unlike the results
above, our theorem only requires a sparsity
condition on subgraphs with at most $k$
vertices.

\begin{theorem}\label{thm:crossingintro}
There exists an absolute constant $c>0$ such
that the following holds. Let $G$ be a loopless
multigraph with $n$ vertices and $e$ edges.
Suppose that for some integer $2\le k\le n$,
every subgraph $H\subseteq G$ with at most
$k$ vertices satisfies $e(H)\le \frac{2e}{3n}v(H).$  Then
\[
\cro(G)
\ge (ck -1)\frac{e^2}{n}.
\]
\end{theorem}

To see that Theorem \ref{thm:crossingintro} implies the result of Chen and Ma stated above, let $G$ be a simple graph with $n$ vertices and $e$ edges, such that every subgraph $H \subset G$ satisfies $e(H) \leq Cv(H)^{1 + \alpha}$.  We can assume that $e > C'n$, where $C'$ is a large constant that depends only on $\alpha$ and $C$. 
Set
$k=\left\lfloor
\left(\frac{2e}{3Cn}\right)^{1/\alpha}
\right\rfloor$.
Then every subgraph $H$ with $v(H)\le k$
satisfies

\[
e(H) \leq Cv(H)^{1 + \alpha}\le Ck^\alpha v(H)
\le \frac{2e}{3n}v(H).
\]
Hence, Theorem~\ref{thm:crossingintro} gives $\cro(G)=\Omega_{C,\alpha}\left(
\frac{e^{2+1/\alpha}}{n^{1+1/\alpha}}
\right).$

 Interestingly, we also obtain the following result for graphs with large girth.  Given a graph $G$ with girth $g$, every subgraph $H\subset G$ on $k \leq g-1$ vertices is a forest and satisfies $e(H) \leq v(H) - 1.$  Thus, Theorem~\ref{thm:crossingintro} implies the following.

\begin{corollary}\label{thm:girthcrossing}
There exist absolute constants $c>0$ and $g_0>0$
such that every graph $G$ with $n$ vertices,
$e\ge 3n/2$ edges, and girth $g\ge g_0$ satisfies
\[
\cro(G)\ge c\frac{ge^2}{n}.
\]
\end{corollary}

\noindent By a result of Erd\H{o}s and Sachs~\cite{ErdosSachs},
for every fixed integer $d\ge 3$, there
exist infinitely many $d$-regular graphs
on $n$ vertices with girth $\Omega(\log n)$.
 Thus, Corollary~\ref{thm:girthcrossing} implies that these graphs have crossing number $\Omega_d(n\log n)$, despite having only $O(n)$ edges.

\subsection{Incidence geometry}

The Szemer\'edi--Trotter theorem~\cite{ST} states that the number of incidences between $m$ points and $n$ lines in the plane is at most $O(m^{2/3}n^{2/3}+m+n)$. As mentioned above, Sz\'ekely~\cite{Sz} gave a short proof using the crossing lemma, an approach later extended by Pach and Sharir~\cite{PachSharir} to families of curves with bounded degrees of freedom. Their result implies the following bound on the number $I(P,\mathcal C)$ of incidences between a point set $P$ and a family $\mathcal C$ of $t$-intersecting curves.

\begin{theorem}[\cite{PachSharir}]\label{thm:pachsharir}
    Let $P$ be an $m$-element point set and let $\mathcal C$ be a collection of $n$ $t$-intersecting curves in the plane.  Then we have
\[
I(P,\mathcal{C})
=
O_t\left(
m^{\frac{t+1}{2t+1}}
n^{\frac{2t}{2t+1}}
+
m
+
n
\right).
\]
    
\end{theorem}

\noindent In Section~\ref{reprove}, we give a new proof
of Theorem~\ref{thm:pachsharir} using Theorem~\ref{main}.
For $t\geq 2$, it remains a major open problem to
determine whether the Pach--Sharir bound is tight.
The best known lower bound is still
$\Omega(m^{2/3}n^{2/3}+m+n)$, attained by the classical
construction of Szemer\'edi and Trotter involving
only points and lines.

A natural approach to improving Theorem \ref{thm:pachsharir} is to
cut curves into pseudo-segments, a technique that has
been particularly successful for pseudo-circles and
pseudo-parabolas. A family of \emph{pseudo-circles}
consists of simple closed Jordan curves, any two of which
intersect in at most two points, crossing properly at
each intersection. A family of \emph{pseudo-parabolas}
is defined similarly, with the curves being graphs of
continuous functions on $\mathbb R$.
Tamaki and Tokuyama~\cite{TT98} initiated the study of
cutting curves into pseudo-segments, showing that
$n$ pseudo-parabolas can be cut into $O(n^{5/3})$
pseudo-segments. Marcus and Tardos~\cite{MT06} improved
this bound to $O(n^{3/2}\log n)$ for both pseudo-circles
and pseudo-parabolas and asked whether one could obtain
an intersection-sensitive bound in terms of the number
of intersecting pairs of curves. Recently, Janzer, Janzer,
Methuku, and Tardos~\cite{JJMT25} improved the bound
to $O(n^{3/2})$. Using Theorem \ref{thm:cutting}, we resolve
the question of Marcus and Tardos.

\begin{theorem}\label{thm:pseudosegmentcutting}
Let $\mathcal C$ be a collection of $n$
pseudo-circles or a collection of $n$
pseudo-parabolas, with $X$ crossings.
Then $\mathcal C$ can be cut into
$O(n+\sqrt{nX})$ pseudo-segments.
\end{theorem}

In particular, since $X\le2\binom{n}{2}$,
Theorem~\ref{thm:pseudosegmentcutting}
yields the bound of Janzer et al.~\cite{JJMT25}.  By the proof of Theorems 4.1 and 4.5 in \cite{AS02} (see also~\cite{ANPPSS04}),
this leads to the following
intersection-sensitive incidence bound.  

\begin{corollary}\label{cor:pseudocircleincidences}
Let $P$ be a set of $m$ points in the plane,
and let $\mathcal C$ be a collection of $n$
pseudo-circles, with $X$ crossings.
Then
\[
I(P,\mathcal C)=O\left(
m^{2/3}X^{1/3}+m+n+\sqrt{nX}
\right).
\]
If, in addition, $\mathcal C$ is a collection of circles, then 
\[
I(P,\mathcal C)=O\left(
m^{2/3}X^{1/3}+m^{6/11}n^{1/11}X^{4/11}+m+n
\right).
\]
\end{corollary}

\medskip
\noindent\textbf{Organization of the paper.}
In Section 2, we establish our simple-cycle
separator theorem, which is used in Section 3
to prove Theorem~\ref{main}.
In Section 4, we prove our cutting lemmas and our results on partitions and spanning trees with low crossing numbers.
Section 5 is devoted to the generalized crossing
lemma, and Section 6 contains our applications
to incidence geometry.
Throughout the paper, all logarithms are
to base $2$ unless stated otherwise.
For the sake of clarity, we omit floor and ceiling
signs whenever they are not crucial.

\section{A simple-cycle separator with prescribed vertex sets}
Let us recall the following simple cycle separator theorem due to Miller \cite{Miller1986}.  Every simple cycle $C$ will be viewed as a simple closed curve in the plane or on the sphere.  
Let $G$ be a 2-connected plane multigraph
on $N\geq 3$ vertices such that every face
has size at most $3$, and let
$w:V(G)\to\mathbb R_{\geq 0}$ be a weight
function with total weight
$W=\sum_{v\in V(G)}w(v)$.  Then $G$ has a simple cycle $C$ of length $O(\sqrt{N})$ such that the total weight of the vertices lying strictly inside $C$ and the total weight of those lying strictly outside $C$ are both at most $3W/4$. The aim of this section is to strengthen Miller's theorem by showing that, for any prescribed sets $Q_1,\ldots,Q_k\subseteq V(G)$, the cycle $C$ can be chosen with the additional property that $|C\cap Q_i|=O_k\!\left(\sqrt{|Q_i|}\right)$.

  First, we recall some previous results. The first result is the following remarkable theorem of Koebe from 1936.

  \begin{theorem}[\cite{K}]\label{koebe}
Given any planar graph $G$ with vertex set
$V(G)=\{v_1,\ldots,v_N\}$ and edge set $E(G)$, we can find a packing $\mathcal{D}=\{D_1,\ldots,D_N\}$
of $N$ circular discs on $\mathbb{S}^2$ such that $D_i$ and $D_j$ touch
each other if and only if $v_iv_j\in E(G)$.
\end{theorem}

  We will also need the following theorem due to Whitney.

\begin{theorem}[\cite{W}]\label{whitney}
Let $G$ be a $3$-connected planar graph. Then any two embeddings of $G$ on $\mathbb S^2$ are equivalent, that is, there exists a homeomorphism of $\mathbb S^2$ that maps every vertex and edge in one embedding to the corresponding vertex and edge in the other.
\end{theorem}

\noindent Thus, given a plane triangulation $G$ on $N\geq 4$ vertices, it suffices to find the desired simple-cycle
separator in any one of its embeddings in $\mathbb S^2$, since equivalent embeddings induce
the same partition of the vertices by every cycle.

We shall use the following weighted extension of a result due to Miller, Teng, Thurston, and Vavasis (See Lemma~2.3.3.1 in \cite{MTTV97}).

\begin{lemma}\label{normalization}
Let $P\subset\mathbb S^2$ be a finite point set, and let $\mu:P\to\mathbb R_{\geq 0}$ be a weight function with total weight $W=\sum_{p\in P}\mu(p)$. Suppose that $\mu(p)<W/4$ for every $p\in P$. Then there exists a M\"obius transformation $\Phi:\mathbb S^2\to\mathbb S^2$ such that every open halfspace of $\mathbb R^3$ whose boundary plane contains the origin contains points of $\Phi(P)$ of total weight at most $3W/4$.
\end{lemma}

\begin{proof}
Miller, Teng, Thurston, and Vavasis proved the corresponding statement for unweighted point sets in  Lemma~2.3.3.1 \cite{MTTV97}. The weighted version follows by a standard blow-up argument.  Let us first consider the case when all weights are rational. Choose a positive integer $N$ such that $N\mu(p)$ is an integer for every $p\in P$, and replace each point $p$ by $N\mu(p)$ copies. Applying Lemma~2.3.3.1 from \cite{MTTV97} to this multiset gives a M\"obius transformation for which every open halfspace through the origin contains at most $3NW/4$ points from this multiset. Since the copies of $p$ contribute exactly $N\mu(p)$ whenever $\Phi(p)$ lies in the halfspace, dividing by $N$ shows that every such halfspace contains weight at most $3W/4$.

For arbitrary real weights, approximate $\mu$ by rational weight functions $\mu_m$ such that $\mu_m(p)\to\mu(p)$ for every $p\in P$. Writing $W_m=\sum_{p\in P}\mu_m(p)$, we may choose the approximations so that $\mu_m(p)<W_m/4$ for every $p\in P$. Since $P$ is finite, there exists $m$ large enough such that for every subset $S \subseteq P$, if $\sum_{p \in S} \mu(p)>3W/4$, then $\sum_{p \in S} \mu_m(p)>3W_m/4$. By applying the rational case to $\mu_m$, the resulting M\"obius transformation $\Phi:\mathbb S^2\to\mathbb S^2$ also satisfies the desired property for $\mu$. 
\end{proof}

We are now ready to prove the following separator theorem.

\begin{theorem}
\label{thm:color-avoiding-separator}
Let \(G\) be a 2-connected plane multigraph on
\(N\geq 3\) vertices such that every face has
size at most $3$, and let
\(w:V(G)\to\mathbb{R}_{\geq 0}\) be a weight function with total weight
\(W\). Given subsets \(Q_1,\ldots,Q_k\subseteq V(G)\), there exists a
simple cycle \(C\) in \(G\) such that $|C|=O_k(\sqrt{N})$ and $|C\cap Q_i|=O_k\!\left(\sqrt{|Q_i|}\right)$ for every $i=1,\ldots,k.$  Moreover, the total weight of the vertices lying strictly inside \(C\),
as well as the total weight of the vertices lying strictly outside
\(C\), is at most \(3W/4\).
\end{theorem}

\begin{proof}

We may assume that $W>0$ and $|Q_i|\geq 1$ for all $i$.
We may further assume that $w(v)<W/4$ for every $v\in V(G)$,
since otherwise a simple cycle of length at most three
containing a vertex of weight at least $W/4$ gives the
desired separator. Likewise, we may assume that every
$2$-cycle of $G$ has more than $3W/4$ weight strictly
inside or outside it.   We will first construct a planar simple graph $H$ inheriting the data from $G$, find a balancing cycle for $H$, and finally lift that cycle back to $G$. To do so, we first embed $G$ on a sphere. 

Fix a pair of vertices $\{u,v\}\subseteq G$ such that the number of edges joining $u,v$ is at least $2$. We consider these edges in cyclic order. These edges divide the sphere into sectors, with each sector bounded between two consecutive edges joining $\{u,v\}$. We claim that exactly one of these sectors has more than $3W/4$ weight strictly inside it. Suppose for a contradiction that the sector with largest interior weight among them has interior weight at most $3W/4$. Since the two edges of this sector cannot form a balancing $2$-cycle, its interior weight is less than $W/4$, which implies that all sectors have interior weight less than $W/4$. Now join consecutive sectors, starting with this sector, until their total interior weight first reaches or exceeds $W/4$. Hence, the accumulated total interior weight lies in $[W/4,W/2)$ and the two edges bounding the accumulated sectors form a balancing $2$-cycle, which is a contradiction. We shall call the closed complement of this unique sector carrying more than $3W/4$ interior weight the \emph{light disc} at $\{u,v\}$, denoted as $B_{u,v}$. Note that $B_{u,v}$ is the unique light disc at $\{u,v\}$, has interior weight less than $W/4$, and contains all the edges between $u,v$. 

Consider all the light discs in $G$ defined by all pairs of vertices which have at least $2$ edges between them. For two distinct such light discs $B_{u,v}$ and $B_{u',v'}$, we claim that either $B_{u,v}$ and $B_{u',v'}$ have disjoint interiors, or one is entirely contained inside the other. By uniqueness of $B_{u,v}$ at $\{u,v\}$, we have that $|\{u,v\}\cap \{u',v'\}|\leq 1$, meaning that the boundaries of $B_{u,v}$ and $B_{u',v'}$ intersect in at most one point. It then follows from simple topology that $B_{u,v}$ and $B_{u',v'}$ have disjoint interiors, or one is entirely contained inside the other, or they together cover the entire sphere. The last case is excluded since they both have weight less than $W/4$. 

Now we can simultaneously collapse all the light discs in $G$ by performing the following operation.  For each inclusion-maximal light disc $B_{u,v}$ bounded by edges $e,f$ joining $u,v$, delete every vertex and edge lying inside $B_{u,v}$ except for the vertices $u,v$ and exactly one edge joining $u,v$, say $e$, which we shall call the \emph{collapsed edge} $e_{u,v}$.  We then put the total interior weight of $B_{u,v}$ on the edge $e_{u,v}$. Denote the resulting subgraph
by $H\subseteq G$ and assign weight zero to all other edges of $H$.
By construction, $H$ is a simple connected plane graph whose
vertices and edges carry total weight $W$, and each vertex and
edge has weight less than $W/4$. Moreover, every face of $H$
has size three, since every face of size two in $G$ is contained
in a light disc, and collapsing the light discs preserves the
sizes of the remaining faces.

By Theorem~\ref{koebe}, there is a packing $\mathcal{D}=\{D_v:v\in V(H)\}$
of circular discs on $\mathbb{S}^2$ whose tangency graph is $H$.  We define a set $P \subset \mathbb S^2$ and a weight function $\mu:P\rightarrow \mathbb R_{\geq 0}$ as follows.  For each disc $D_v \in \mathcal D$, place a point $p_v \in \mathbb S^2$ at the center of $D_v$ with weight $\mu(p_v)  = w(v)$; for each collapsed edge $e_{u,v}$, place a point $p_{e_{u,v}} \in \mathbb S^2$ at the tangency point between the discs $D_u$ and $D_v$, with weight $\mu(p_{e_{u,v}})=w(e_{u,v})<W/4$.  Let $P$ be the resulting set of points on $\mathbb S^2$. 

We apply Lemma \ref{normalization} to $P$ with weight function $\mu$, to obtain a M\"obius transformation $\Phi:\mathbb S^2\rightarrow \mathbb S^2$ such that every open halfspace of $\mathbb R^3$ whose boundary plane contains the origin contains points of $\Phi(P)$ of total weight at most $3W/4$.   Let $D'_v:=\Phi(D_v)$ be the transformed cap corresponding to vertex $v\in V(H)$ and set $\mathcal D'=  \{D'_v: v\in V(H)\}$.  Since $\Phi$ is a Möbius
transformation, it maps circles to circles and preserves tangencies.  Hence
the caps $D'_v$ still form a circle packing whose tangency graph is $H$.
Moreover, since $\Phi$ is a homeomorphism of $\mathbb S^2$, every $\Phi(p_v)$ remains inside $D'_v$, every $\Phi(p_{e_{u,v}})$ is still the tangency point between $D'_u$ and $D'_v$, and every open hemisphere contains at most $3W/4$ weight of $\Phi(P)$.   

Given the collection of discs $\mathcal D'$ on $\mathbb S^2$, we choose a random great circle $\Gamma$ by choosing its unit normal vector uniformly on $\mathbb S^2$. For each cap $D'_v$, let $r_v$
denote its spherical radius. Since $\operatorname{area}(D'_v)
=2\pi(1-\cos r_v)\ge \frac{4}{\pi}r_v^2,$ and the area of the sphere is $4\pi$, we have $\sum_{v\in V(H)}r_v^2\le\pi^2.$

If $0\le r_v\le \pi/2$, then $\Gamma\cap D'_v\neq\emptyset$ if and only if the spherical distance between the normal vector of $\Gamma$ and the center of $D'_v$ lies between $\frac{\pi}{2}-r_v$ and $\frac{\pi}{2}+r_v$. Hence, 
\[
        \mathbb P[\Gamma\cap D'_v\neq\emptyset] \leq \frac{(2r_v)(2\pi)}{4\pi} = r_v.
\]

\noindent If $r_v>\pi/2$, then  $\operatorname{area}(D'_v) > 2\pi$, and there can be only one such $D'_v$.   By Cauchy--Schwarz,
\[
        \sum_{v\in V(H)} r_v
        \le
        \sqrt N\left(\sum_{v\in V(H)}r_v^2\right)^{1/2}
        =
        O(\sqrt N).
\]
Thus if $X$ is the number of caps $D'_v$ crossed by $\Gamma$, we have $\mathbb E[X] = O(\sqrt N)$. Similarly, for each color class $Q_i$,
\[
        \sum_{v\in Q_i \cap V(H)} r_v
        \le
        \sqrt{|Q_i \cap V(H)|}
        \left(\sum_{v\in V(H)}r_v^2\right)^{1/2}
        =
        O(\sqrt{|Q_i|}).
\]
Hence if $Y_i$ is the number of vertices $v \in Q_i$ such that $\Gamma$ crosses the cap $D'_v$, we have  $\mathbb E[Y_i] = O(\sqrt{|Q_i|})$. 
By Markov's inequality,
\[
\Pr\!\left(X>2(k+1)C\sqrt{N}\right)
\le \frac{1}{2(k+1)}
\]
and, for each $i\in\{1,\ldots,k\}$,
\[
\Pr\!\left(Y_i>2(k+1)C\sqrt{|Q_i|}\right)
\le \frac{1}{2(k+1)}.
\]
By the union
bound, the probability that $X=O_k(\sqrt{N})$ and $
Y_i=O_k\!\left(\sqrt{|Q_i|}\right)$ for every $i\in\{1,\ldots,k\}$ is at least 1/2. Hence, there exists a great circle $\Gamma$ for which all of these bounds hold. Fix such a great circle $\Gamma$.  Without loss of generality, we may also assume that $\Gamma$ is in general position with respect to the packing $\mathcal D'$, meaning that it is not tangent to any cap boundary and it avoids all tangency points. We shall find a balancing separator cycle in $G$ using $\Gamma$.

Let $Z:=\{v\in V(H):D'_v\cap \Gamma\neq\emptyset\}$ and set $s = |Z|$.  Suppose that $s\ge 3$.  Let $    D'_{v_1},D'_{v_2},\ldots,D'_{v_s}$ be the discs in $\mathcal D'$ corresponding to $Z$, ordered as they appear along $\Gamma$. Notice that $v_jv_{j+1}\in E(H)$ 
for every $j$, with indices taken modulo $s$.  Indeed, after $\Gamma$ leaves $D'_{v_j}$ and before it enters $D'_{v_{j+1}}$, the corresponding open arc of $\Gamma$ lies in the complement of all caps. Since $\Gamma$ avoids all
tangency points, this open arc lies in a single complementary face of the packing.  Because $H$ is triangulated, every complementary face of the packing is bounded by three mutually tangent caps.  Therefore $D'_{v_j}$ and $D'_{v_{j+1}}$ are tangent, and so $v_jv_{j+1}$ is an edge of $H$.

Hence, the walk $(v_1,v_2,\ldots v_s,v_1)$ corresponds to a simple cycle of $H$.  Let $C$ be this cycle.  Then $$|C|=|Z| = O_k(\sqrt{N})$$ and $$|C\cap Q_i|=|Z\cap Q_i|  = O_k(\sqrt{|Q_i|})$$ for all $i$. For $u\notin Z$, since $D'_u\cap \Gamma=\emptyset$ and $D'_u$ is connected, $D'_u$ lies entirely in one of the two open hemispheres bounded by $\Gamma$.  If $u,u'\notin Z$ are adjacent, then $D'_u$ and $D'_{u'}$ are
tangent. They cannot lie on opposite sides of $\Gamma$, since otherwise their tangency
point would lie on $\Gamma$, which is a contradiction.  Hence, each connected component of $H \setminus Z$ has all its corresponding caps on one side of $\Gamma$.

Now suppose either $|Z|=1$ or $|Z|=2$. Since $H$ is $3$-connected or $|V(H)|\le 3$, $H \setminus Z$ is connected and has all its corresponding caps on one side of $\Gamma$.  If $Z=\{v\}$, take a triangular face incident with $v$ and let $C$ be its boundary. If $Z=\{u,v\}$, then $u$ and $v$ are adjacent. We then take $C$ to be the boundary of a triangular face incident with the edge $uv$. In either case, $C$ has length $3$, contains $Z$, and the corresponding statements hold.

Finally, it remains to lift this simple cycle back to $G$ and verify the weight balance. We first prove the case for $|Z|\ge 3$.  Let $\mathcal H^+$ and $\mathcal H^-$ be the two open hemispheres bounded by $\Gamma$. Note that if $C$ doesn't contain any collapsed edge, then $C$ is already a simple cycle in $G$. Otherwise, we use the cyclic order of the
discs intersected by $\Gamma$ to identify the
two sides of $C$ with the hemispheres
$\mathcal H^+$ and $\mathcal H^-$.  Indeed, in the circle-packing embedding,
$\Gamma$ can be deformed into the cycle $C$
without crossing any points associated with vertices outside $C$, or any tangency points
corresponding to edges outside $C$.  For each
collapsed edge $e_{u,v}\in E(C)$, we replace
it by one of the two edges bounding $B_{u,v}$,
chosen so that the interior of $B_{u,v}$ lies
on the side corresponding to the hemisphere
containing $\Phi(p_{e_{u,v}})$. Hence, we have lifted $C \subseteq H$ back to a simple cycle $\tilde{C}\subseteq G$.  
We label the two sides of $\tilde C$ as the
$\mathcal H^+$ side and the $\mathcal H^-$ side,
according to the corresponding hemispheres.

By the construction above, the caps corresponding
to vertices of $H$ in each connected component
of $G-V(\tilde C)$ lie entirely in either
$\mathcal H^+$ or $\mathcal H^-$.   If $w$ is a vertex in the interior of $\tilde{C}$ and $w\in V(H)$, then the entire cap $D'_w$ is contained in $\mathcal H^+$, and thus all points from $\Phi(P)$ associated with $w$ also lie in $\mathcal H^+$. If $w$ is a vertex inside the interior of $\tilde{C}$ and $w\notin V(H)$, then the weight of $w$ belongs to a collapsed edge $e_{u,v}$ such that $\Phi(p_{e_{u,v}})\in \mathcal H^+$. Hence the total weight of the vertices in the interior of $\tilde{C}$ is less than or equal to the total weight of the atoms contained in $\mathcal H^+$, which
is at most $3W/4$. The same argument applies on the $\mathcal H^-$ side. Thus each side of the cycle has weight at most $3W/4$. Now if $|Z|= 1,2$ and $C$ has length $3$, then we simply replace every collapsed edge $e_{u,v}$ of $C$ by the edge bounding $B_{u,v}$ so that the interior of $B_{u,v}$ lies inside the cycle $C$. Then the weight strictly inside $C$ is less than $3W/4$ since each light disc has interior weight less than $W/4$; the weight strictly outside $C$ is at most $3W/4$ by construction. This completes the proof.\end{proof}

\section{An $r$-division with prescribed vertex sets}

In this section, we combine Theorem \ref{thm:color-avoiding-separator} with a modified version of the Klein-Mozes-Sommer $r$-division algorithm \cite{KMS13} to prove Theorem \ref{main}.  Let us recall the basic definitions.  Given a planar graph $G$ embedded in the plane, a \emph{region} $R\subset G$ is an edge-induced connected subgraph of $G$.  A \emph{division} of \(G\) is a collection of regions \(\mathcal R=\{R_1,\dots,R_m\}\) such that each edge of \(G\) lies in at least one region \(R_i\).
Given a division \(\mathcal R\) of \(G\), a vertex \(v\in V(G)\) is called a \emph{boundary vertex} if it lies in more than one region of \(\mathcal R\).
For convenience, we denote by \(b(R)\subseteq V(R)\) the set of boundary vertices of a region \(R\).   A \emph{hole} of a region \(R\) is a face of \(R\) that is not a face of \(G\).

We now briefly describe the proof of Theorem \ref{main}. The proof uses a recursive separator decomposition based on the algorithm of Klein, Mozes, and Sommer \cite{KMS13}, together with Theorem~\ref{thm:color-avoiding-separator}. We encode the recursion by a rooted binary tree \(\mathcal T\), whose nodes correspond to regions of \(G\), and recursively cut each region along a suitable cycle separator, balancing the number of vertices, boundary vertices, vertices of each \(Q_i\), boundary vertices of each \(Q_i\), and holes. The recursion terminates when all of the required size conditions are satisfied, and the leaf regions form the desired division \(\mathcal R\). The main task is to bound \(|\mathcal R|\), which we do by analyzing the recursion tree in four stages. The first two stages are a slight modification of the analysis in \cite{KMS13}, controlling the number of vertices and boundary vertices of the regions.  The last two stages repeat the same ideas for the sets \(Q_i\), controlling the number of vertices from $Q_i$ in each region and on the boundary.

We will need the following lemma to bound the vertex overcount in the recursion tree.  It is a simple variant of Lemma~2 in \cite{KMS13}, and we include the full proof in Appendix \ref{app}.

\begin{lemma}
\label{lem:kms-recurrence}
Let $1/2\le \lambda<1$, and let $c,c'$ be positive constants, and let
\[
T_\tau(m)\le
\begin{cases}
c'm^\lambda+
\displaystyle\max_{\alpha_1,\ldots,\alpha_a}
        \sum_{j=1}^{a} T_\tau(\alpha_jm), & m>\tau,\\[1em]
0, & m\le \tau,
\end{cases}
\]
where $a\ge2$ is a constant and the maximum is over all
$\alpha_1,\ldots,\alpha_a\ge 0$ such that
\begin{enumerate}
    \item[(i)] $ \displaystyle\sum_{j=1}^{a}\alpha_j
    \le 1+\frac{c}{\sqrt m}$.

    \item[(ii)] $\alpha_j\le \dfrac34+\dfrac{c}{\sqrt m}$
    for all $j$.
\end{enumerate}
Then, for $\tau$ sufficiently large, $      T_\tau(m)=O\left(\frac{m}{\tau^{1-\lambda}}\right).$  
\end{lemma}

\medskip

\begin{proof}[Proof of Theorem \ref{main}]
 
We follow the arguments of Klein, Mozes, and Sommer \cite{KMS13}, and construct a rooted binary tree \(\mathcal T\) whose nodes \(x\) correspond to regions \(R_x\subseteq G\), with the root \(\hat x \in \mathcal T\) corresponding to \(G\).  Given a node $x \in \mathcal T$, we define $n(x) = |V(R_x)|$, $\beta(x) = |b(R_x)|$, $q_i(x) = |Q_i\cap V(R_x)|$, $\beta_i(x)  = |Q_i\cap b(R_x)|$, and $h(x)$ to be the number of holes in region $R_x$.  A set $S\subseteq\mathcal T$ is an \emph{antichain}
if no two nodes of $S$ are ancestors of one another.
An antichain $S$ is \emph{maximal} if every path from
the root to a leaf of $\mathcal T$ intersects $S$.
More generally, a \emph{maximal antichain below $x$}
is an antichain consisting of nodes in the subtree rooted
at $x$ that intersects every path from $x$ to a leaf.

Let \(c_0=c_0(k)\) be a sufficiently large constant that will be determined later.  A node
\(x\in\mathcal T\) becomes a leaf whenever
\[
n(x)\le c_0r,\qquad
\beta(x)\le c_0\sqrt r,\qquad
h(x)\le c_0,
\]
and, for every \(i=1,\ldots,k\),
\[
q_i(x)\le c_0\rho_i,
\qquad
\beta_i(x)\le c_0\sqrt{\rho_i}.
\]

Suppose $x\in\mathcal T$ does not satisfy all of the
inequalities above, and let $R_x$ be the corresponding
region. The two children of $x$ will be $x_0$ and $x_1$, corresponding to
regions $R_{x,0}$ and $R_{x,1}$, defined as follows.
Let $\ell$ be the depth of $x$ in $\mathcal T$.  As in \cite{KMS13}, we first triangulate each hole
of $R_x$ by placing an artificial vertex inside the
hole and connecting it by artificial edges to every
occurrence of a vertex on its boundary walk. This
may create parallel edges. Denote the resulting plane multigraph by $R'_x$.  By construction, $R'_x$ is connected and
every face has size at most $3$. Since $h(x)=O_k(1)$, we have
\[
|V(R'_x)|=O_k(n(x)).
\]
Set $s=2k+3$.

According to $\ell \pmod s$, we apply
Theorem~\ref{thm:color-avoiding-separator} to \(R_x'\), with prescribed
vertex sets $Q_1\cap V(R_x),\ldots,Q_k\cap V(R_x),$ and with the following choice of weights:
\begin{itemize}
    \item if \(\ell\equiv0\pmod s\), assign weight \(1\) to every
    natural vertex of \(R_x\);

    \item if \(\ell\equiv1\pmod s\), assign weight \(1\) to every
    boundary vertex in \(b(R_x)\);

    \item if \(\ell\equiv2i\pmod s\), where \(1\le i\le k\), assign
    weight \(1\) to every vertex of
    \(Q_i\cap V(R_x)\);

    \item if \(\ell\equiv2i+1\pmod s\), where \(1\le i\le k\), assign
    weight \(1\) to every vertex of
    \(Q_i\cap b(R_x)\);

    \item if \(\ell\equiv2k+2\pmod s\), assign weight \(1\) to the
    artificial vertex placed in each hole of \(R_x\).
\end{itemize}
All vertices not specified above receive weight \(0\).

Thus, during every \emph{block} of \(s\) consecutive levels, the recursion balances once each of $n$, $\beta$, $q_1, \beta_1,\ldots,q_k,\beta_k$, $h$.  At every node \(x\), Theorem~\ref{thm:color-avoiding-separator} gives a simple cycle separator \(C_x\) satisfying
\[
|C_x|=O_k(\sqrt{n(x)})
\qquad\text{and}\qquad
|C_x\cap Q_i|=O_k(\sqrt{q_i(x)})
\]
for every \(i=1,\ldots,k\). Moreover, the weight on each side of \(C_x\) is at most three-fourths of the total weight being balanced.  The cycle $C_x$ partitions the faces
of $R'_x$ into two sets $F_0$ and $F_1$,
according to whether they lie inside or
outside $C_x$. For $j=0,1$, let $R_{x,j}$
be the subgraph consisting of the natural
edges bounding faces in $F_j$, together
with the natural edges of $C_x$.

\begin{observation}
The graphs \(R_{x,0}\) and \(R_{x,1}\) are connected.
\end{observation}

\begin{proof}
Consider one side of \(C_x\) in the triangulated graph.  This subgraph is connected.  Whenever a walk in this subgraph uses artificial edges inside a hole of \(R_x\), replace the portion of the walk through the artificial vertex by the corresponding walk along the boundary of the hole on the same side of \(C_x\).  After performing this replacement for every hole, we obtain a walk using only edges of \(R_x\).  Hence the corresponding child region is connected.  The same argument applies to the other child.
\end{proof}

Notice that for every node $x \in \mathcal T$, we have $h(x) \leq 4(2k + 3)$.  Indeed, $G$ has no holes, which corresponds to the root $\hat x \in \mathcal T$, and each separator creates at most one new hole in a child.  After every $2k+3$ levels, there is a round balancing the number of holes, and satisfying
\[
h(x_0), h(x_1)\le \frac34 h(x)+1 \leq 3(2k + 3) + 1.
\]
Since we add at most $2k + 2$ holes between the hole balancing round, we have at most $4(2k + 3)$ holes in total.

To obtain the desired bound on $|\mathcal R|$, we analyze
the recursion tree $\mathcal T$ in four stages.
In the first stage, starting from the root $\hat x$,
let $S_r$ be the set of first nodes encountered on each
branch whose regions have at most $c_0r$ vertices.
In the second stage, starting from each node in $S_r$,
we continue down each branch until the boundary size
first becomes at most $c_0\sqrt r$, and denote the resulting
set by $S'_r$.
In the third stage, starting from each node in $S'_r$,
we continue until, for every $i$, the number of vertices
from $Q_i$ becomes at most $c_0\rho_i$, and denote the
resulting set by $S_{\rho}$.
Finally, in the fourth stage, starting from each node
in $S_{\rho}$, we continue until, for every $i$,
the number of boundary vertices from $Q_i$ becomes at most
$c_0\sqrt{\rho_i}$, and denote the resulting set
by $S'_{\rho}$.  All four sets $S_r$, $S'_r$, $S_{\rho}$,
and $S'_{\rho}$ are maximal antichains
of $\mathcal T$.  We use the regions corresponding to
$S'_{\rho}$ to form the desired division.  We will bound their sizes and,
in particular, show that
\[
|S'_{\rho}|=|\mathcal R|
=
O_k\!\left(
\frac Nr+\sum_{i=1}^k\frac{|Q_i|}{\rho_i}
\right).
\]

Let \(x\in\mathcal T\) be a non-leaf node and let $R_x\subset G$ be the corresponding region.  As described above, we let \(R'_x\) be the resulting plane triangulation by adding the artificial vertices and edges.  Hence, 
\[
|V(R'_x)|=n(x)+O_k(1).
\]
Thus, Theorem~\ref{thm:color-avoiding-separator} gives $
|C_x|=O_k(\sqrt{n(x)})$ and $|C_x\cap Q_i|=O_k(\sqrt{q_i(x)})$ for every \(i\). If \(x_0,x_1\) are the children of \(x\), then
\[
\begin{aligned}
n(x_0)+n(x_1)
&\le n(x)+O_k(\sqrt{n(x)}),
&\qquad
\beta(x_0)+\beta(x_1)
&\le \beta(x)+O_k(\sqrt{n(x)}),\\
q_i(x_0)+q_i(x_1)
&\le q_i(x)+O_k(\sqrt{q_i(x)}),
&
\beta_i(x_0)+\beta_i(x_1)
&\le \beta_i(x)+O_k(\sqrt{q_i(x)}),
\end{aligned}
\]
for every \(i\). Moreover, in the round in which the corresponding quantity is balanced,
\[
\begin{aligned}
\max_j n(x_j)
&\le \frac34 n(x)+O_k(\sqrt{n(x)}),
&\qquad
\max_j \beta(x_j)
&\le \frac34 \beta(x)+O_k(\sqrt{n(x)}),\\
\max_j q_i(x_j)
&\le \frac34 q_i(x)+O_k(\sqrt{q_i(x)}),
&
\max_j \beta_i(x_j)
&\le \frac34 \beta_i(x)+O_k(\sqrt{q_i(x)}).
\end{aligned}
\]

Since \(s=2k+3\), every \(s\) consecutive levels contain one balancing round for each of these quantities. Hence, if \(y_1,\ldots,y_a\) are the descendants of \(x\in\mathcal T\) obtained after \(s\) levels, with certain branches possibly stopping early, then \(a\le 2^s\), and
\begin{equation}\label{eq:block-split}
\begin{aligned}
\sum_{j=1}^a n(y_j)
&\le n(x)+O_k(\sqrt{n(x)}),
&\qquad
\sum_{j=1}^a \beta(y_j)
&\le \beta(x)+O_k(\sqrt{n(x)}),\\
\sum_{j=1}^a q_i(y_j)
&\le q_i(x)+O_k(\sqrt{q_i(x)}),
&
\sum_{j=1}^a \beta_i(y_j)
&\le \beta_i(x)+O_k(\sqrt{q_i(x)}),
\end{aligned}
\end{equation}
for every \(i\). 
Moreover, for each descendant $y_j$ whose branch
survives the entire block of $s$ levels, we have

\begin{equation}\label{eq:block-balance}
\begin{aligned}
n(y_j)
&\le \frac34 n(x)+O_k(\sqrt{n(x)}),
&\qquad
\beta(y_j)
&\le \frac34 \beta(x)+O_k(\sqrt{n(x)}),\\
q_i(y_j)
&\le \frac34 q_i(x)+O_k(\sqrt{q_i(x)}),
&
\beta_i(y_j)
&\le \frac34 \beta_i(x)+O_k(\sqrt{q_i(x)}).
\end{aligned}
\end{equation}

\medskip
\noindent
\emph{Stage 1.}
For a node \(x\), let \(S_r(x)\) be the set of first descendants \(y\) of \(x\)
encountered such that \(n(y)\le c_0r\), including \(x\) itself if this
inequality already holds. Set $S_r=S_r(\hat x).$  For any antichain \(S\) of descendants of \(x \in \mathcal T\), define
\[
L(x,S)=-n(x)+\sum_{y\in S}n(y).
\]
Thus \(L(x,S)\) is the total vertex overcount created between \(x\) and \(S\).  Define
\[
T_r(m)=
\begin{cases}
\displaystyle
\max\left\{
L(x,S_r(x)):
x\in\mathcal T,\ n(x)\leq m,\ \ell(x)\equiv 0\pmod s
\right\},
& m\ge c_0r,\\[1em]
0,
& m<c_0r.
\end{cases}
\]
Fix a node \(x\in \mathcal T \) with $n(x) > c_0r$ and $\ell(x)\equiv 0\pmod s,$ and let \(y_1,\ldots,y_a\) be the nodes obtained at the end of a block
of \(s\) levels, with branches stopped earlier if they reach \(S_r\).
By \eqref{eq:block-split},
\[
\sum_{j=1}^a n(y_j)
\le
n(x)+O_k\left(\sqrt{n(x)}\right).
\]
Thus the vertex overcount created during this block is
\[
L(x,\{y_1,\ldots,y_a\})
=
-n(x)+\sum_{j=1}^a n(y_j)
=
O_k\left(\sqrt{n(x)}\right).
\]
Therefore
\[
T_r(m)\le
\begin{cases}
O_k(\sqrt m)+
\displaystyle\max_{\alpha_1,\ldots,\alpha_a}
\sum_{j=1}^{a} T_r(\alpha_jm),
& m>c_0r,\\[1em]
0,
& m\le c_0r,
\end{cases}
\]

\noindent Moreover, since $\ell(x)\equiv0\pmod s$,
the separator chosen at $x$ balances the number
of vertices. Hence, each $y_j$ satisfies
\[
n(y_j)
\leq \frac34 n(x)+O_k(\sqrt{n(x)})
\leq \frac34 m+O_k(\sqrt m).
\]
Setting $\alpha_j=n(y_j)/m$, we obtain
\[
\alpha_j
\leq \frac34+O_k\left(\frac1{\sqrt m}\right),
\qquad
\sum_{j=1}^a\alpha_j
\leq 1+O_k\left(\frac1{\sqrt m}\right).
\]
Thus, by Lemma~\ref{lem:kms-recurrence}
with $\lambda=1/2$ and $c_0r$ sufficiently large,
we obtain $T_r(m)=O_k(m/\sqrt r)$.
Since $n(\hat x) = N$, this implies $L(\hat x,S_r)
=
O_k\left(N/\sqrt r\right).$

Since the regions \(R_x\), \(x\in S_r(\hat x)\), cover \(G\), we have
\[
\sum_{x\in S_r(\hat x)} n(x) = N + L(\hat x, S_r)
=
N+O_k\left(\frac{N}{\sqrt r}\right)
=
O_k(N),
\]
and
\begin{equation}\label{eq:stage-one-boundary}
\sum_{x\in S_r(\hat x)} \beta(x)
=
O_k\left(\frac{N}{\sqrt r}\right).
\end{equation}

Let $P$ be the set of parents of nodes in $S_r$. By the
definition of $S_r$, we have $n(y)>c_0r$ for every $y\in P$.
For each integer $j\geq 0$, let
\[
P_j=\{y\in P:2^jc_0r<n(y)\leq 2^{j+1}c_0r\}.
\]
By \eqref{eq:block-balance}, each branch of $\mathcal T$
contains at most $O_k(1)$ nodes in $P_j$, and hence $P_j$
can be partitioned into $O_k(1)$ antichains.
Since the regions corresponding to the descendants in $S_r$
of any node $y\in P$ cover $R_y$, the sum of $n(y)$ over
any antichain in $P$ is at most
$\sum_{x\in S_r}n(x)=O_k(N)$. Thus, $|P_j|=O_k\left(\frac{N}{2^jr}\right).$  Summing over all $j\geq 0$, we obtain $|P|=O_k\left(N/r\right).$
Since each node in $P$ has two children,
we have
\begin{equation}\label{eq:stage-one-count}
|S_r|
=
O_k\left(\frac{N}{r}\right).
\end{equation}

\medskip
\noindent
\emph{Stage 2.}
Starting from each \(x\in S_r\), continue down every branch until the boundary size first satisfies $\beta(y)\le c_0\sqrt r,$ and let \(S'_r(x)\) be the resulting set of nodes.  Set
\[
S'_r=\bigcup_{x\in S_r}S'_r(x).
\]
Every descendant of a node in \(S_r\) has at most \(c_0r\) natural vertices, and therefore, every separator below \(S_r\) contains at most \(O_k(\sqrt r)\) natural vertices.

\begin{claim}\label{claim:stage-one-boundary}
There are constants \(c_3,c_4>0\), depending only on \(k\), such that, for every \(x\in S_r(\hat x)\),
\[
|S'_r(x)|
\le
\max\left\{
1,\,
\frac{\beta(x)}{c_3\sqrt r}-c_4
\right\}.
\]
\end{claim}

\begin{proof}
We proceed by induction on the depth of the subtree rooted at \(x\). If $\beta(x)\le c_0\sqrt r,$ then \(S'_r(x)=\{x\}\), and the claim is immediate.  Suppose now that $\beta(x)>c_0\sqrt r.$  Let \(y_1,\ldots,y_a\) be the rootmost descendants \(y\) of \(x\) such that either $\beta(y)\le c_0\sqrt r$ or $\ell(y)-\ell(x)=s.$  Clearly $a\le2^s.$  Relabel the \(y_j\)'s so that
\[
|S'_r(y_1)|
\ge
|S'_r(y_2)|
\ge\cdots\ge
|S'_r(y_a)|
\]
and let $q:=
\left|
\left\{
j:|S'_r(y_j)|>1
\right\}
\right|.$  By \eqref{eq:block-split}, we have $
\sum_{j=1}^a \beta(y_j)
\le
\beta(x)+O_k(\sqrt r).$  The proof falls into the following cases.

\medskip

\noindent\emph{Case 1.}
Suppose \(q=0\). Then we have $|S'_r(x)|\le2^s.$  Since \(\beta(x)>c_0\sqrt r\), by taking \(c_0\) sufficiently large we have
\[
|S'_r(x)|
\le
2^s
<
\frac{c_0}{c_3}-c_4
\le
\frac{\beta(x)}{c_3\sqrt r}-c_4.
\]

\medskip

\noindent\emph{Case 2.}
Suppose \(q=1\). Then
\[
|S'_r(x)|
=
|S'_r(y_1)|+(a-1)
\le
|S'_r(y_1)|+(2^s-1).
\]
Since \(y_1\) survives the entire block of \(s\) levels, one of the separators on the path from \(x\) to \(y_1\) is a \(\beta\)-balancing round.  By \eqref{eq:block-balance}, we have
\[
\beta(y_1)
\le
\frac34\beta(x)+c_k\sqrt r.
\]
By the induction hypothesis,
\begin{align*}
|S'_r(x)|
&\le
\frac{\beta(y_1)}{c_3\sqrt r}
-c_4
+(2^s-1)\\
&\le
\frac{\frac34\beta(x)+c_k\sqrt r}{c_3\sqrt r}
-c_4
+(2^s-1)\\
&=
\frac{\beta(x)}{c_3\sqrt r}
-
\frac{\beta(x)}{4c_3\sqrt r}
+
\frac{c_k}{c_3}
-c_4
+(2^s-1)\\
&\le
\frac{\beta(x)}{c_3\sqrt r}
-
\frac{c_0}{4c_3}
+
\frac{c_k}{c_3}
-c_4
+(2^s-1).
\end{align*}
Taking \(c_0\) sufficiently large gives
\[
|S'_r(x)|
\le
\frac{\beta(x)}{c_3\sqrt r}-c_4.
\]

\medskip

\noindent\emph{Case 3.}
Suppose \(q\ge2\). Applying the induction hypothesis to
\(y_1,\ldots,y_q\), and using
\eqref{eq:block-split}, gives
\begin{align*}
|S'_r(x)|
&=
\sum_{j=1}^q|S'_r(y_j)|+(a-q)\\
&\le
\sum_{j=1}^q
\left(
\frac{\beta(y_j)}{c_3\sqrt r}-c_4
\right)
+(2^s-q)\\
&\le
\frac{\beta(x)+c_k\sqrt r}{c_3\sqrt r}
-qc_4+(2^s-q)\\
&=
\frac{\beta(x)}{c_3\sqrt r}
+
\frac{c_k}{c_3}
+
2^s-q(c_4+1).
\end{align*}
Since \(q\ge2\), choosing \(c_4\) sufficiently large gives
$|S'_r(x)|
\le
\frac{\beta(x)}{c_3\sqrt r}-c_4.$
\end{proof}
\noindent Combining Claim \ref{claim:stage-one-boundary} with \eqref{eq:stage-one-boundary} and \eqref{eq:stage-one-count}, we have
\begin{equation}
\begin{aligned}
|S'_r|
&= \sum\limits_{x\in S_r}|S'_r(x)|  \\
 & = O_k\left(
|S_r|+
\frac1{\sqrt r}\sum_{x\in S_r}\beta(x)
\right)\\
&=
O_k\left(\frac Nr\right).
\end{aligned}
\end{equation}

\medskip
\noindent
\emph{Stage 3.}
We now control the number of vertices from the sets
\(Q_1,\ldots,Q_k\) in each region. We do this one set at a time.
Set \(S^{(0)}=S'_r\). For \(i=1,\ldots,k\), starting from each
\(x\in S^{(i-1)}\), continue down every branch until
\(q_i(y)\le c_0\rho_i\), and let \(S_i(x)\) be the resulting set
of nodes. That is, \(S_i(x)\) is the set of descendants \(y\) of \(x\)
such that \(q_i(y)\le c_0\rho_i\), but the region corresponding
to the parent of \(y\) has more than \(c_0\rho_i\) vertices of \(Q_i\).
If \(q_i(x)\le c_0\rho_i\), set \(S_i(x)=\{x\}\).
Set $S^{(i)}:=\bigcup_{x\in S^{(i-1)}}S_i(x)$ and
$S_{\rho}=S^{(k)}$.

Fix \(i\in\{1,\ldots,k\}\). As in Stage~1, we first bound
the vertex overcount from $Q_i$. For a maximal antichain $S$
below a node \(x\in\mathcal T\), define
\[
L_i(x,S)=-q_i(x)+\sum_{y\in S}q_i(y).
\]
Thus \(L_i(x,S)\) is the total \(Q_i\)-vertex overcount
created between \(x\) and \(S\). In order to bound
$L_i(x,S_i(x))$ and $|S_i(x)|$ simultaneously, we define
\[
T_{\rho_i}(m)=
\begin{cases}
\displaystyle
\max\left\{
L_i(x,S_i(x))
+\sqrt{\rho_i}\bigl(|S_i(x)|-1\bigr):
x\in\mathcal T,\ q_i(x)\leq m
\right\},
& m>c_0\rho_i,\\[1em]
0,
& m\le c_0\rho_i.
\end{cases}
\]
The term
$\sqrt{\rho_i}(|S_i(x)|-1)$ accounts for the additional
regions created, where $\sqrt{\rho_i}$ is the scale of the
$Q_i$-vertex overcount near the stopping threshold.

Let \(x\in\mathcal T\) with \(q_i(x)>c_0\rho_i\), and
let \(y_1,\ldots,y_a\) be the nodes obtained by following
each branch for \(s\) levels below $x$, stopping earlier
if the branch reaches $S_i(x)$.
Clearly \(a\le 2^s\). By \eqref{eq:block-split},
\[
L_i(x,\{y_1,\ldots,y_a\})
=-q_i(x)+\sum_{j=1}^a q_i(y_j)
=O_k\left(\sqrt{q_i(x)}\right).
\]

Without loss of generality, let us assume that $y_1,\ldots, y_b$ appear at the end of the block of $s$ levels, where $b \leq a$.  Since $S_i(y_j)=\{y_j\}$ for $b<j\le a$, and $q_i(x) > c_0\rho_i$, we have
\[
L_i(x,S_i(x))+\sqrt{\rho_i}(|S_i(x)|-1)
\le O_k(\sqrt{q_i(x)})+
\sum_{j=1}^bT_{\rho_i}(q_i(y_j)).
\]
Hence, 
\[
T_{\rho_i}(m)\le
\begin{cases}
\displaystyle
O_k(\sqrt m)+
\max_{\alpha_1,\ldots,\alpha_a}
\sum_{j=1}^a T_{\rho_i}(\alpha_jm),
& m>c_0\rho_i,\\[1em]
0,
& m\le c_0\rho_i.
\end{cases}
\]
By setting $\alpha_j=q_i(y_j)/m$, $1\leq j \leq b$,
\eqref{eq:block-split} and \eqref{eq:block-balance} give
\[
\sum_{j=1}^b\alpha_j
\le1+O_k\left(\frac1{\sqrt m}\right),
\qquad
\alpha_j\le\frac34+O_k\left(\frac1{\sqrt m}\right).
\]
By Lemma~\ref{lem:kms-recurrence} with
\(\lambda=1/2\) and \(c_0\rho_i\) sufficiently large,
we obtain $T_{\rho_i}(m)
=O_k\left(m/\sqrt{\rho_i}\right).$  Since
\[
\sqrt{\rho_i}\bigl(|S_i(x)|-1\bigr)
\le T_{\rho_i}(q_i(x))
=O_k\left(\frac{q_i(x)}{\sqrt{\rho_i}}\right)
\]
whenever \(q_i(x)>c_0\rho_i\), and \(S_i(x)=\{x\}\) when
\(q_i(x)\le c_0\rho_i\), we have $|S_i(x)|
=O_k\left(1+\frac{q_i(x)}{\rho_i}\right)$.  Likewise, the same argument shows $L_i(x,S_i(x)) =O_k\left(q_i(x)/\sqrt{\rho_i}\right).$

Let $S$ be any maximal antichain in $\mathcal T$.
By the preceding bound, $L_i(\hat x,S_i(\hat x))
=O_k\left(|Q_i|/\sqrt{\rho_i}\right).$  The splits above $S$ at nodes with $q_i(x)>c_0\rho_i$
contribute at most $L_i(\hat x,S_i(\hat x))$ to the
$Q_i$-vertex overcount. Every remaining split contributes
at most $O_k(\sqrt{\rho_i})$, and there are at most
$|S|-1$ such splits. Hence
\[
L_i(\hat x,S)
=O_k\left(
\frac{|Q_i|}{\sqrt{\rho_i}}
+\sqrt{\rho_i}\,|S|
\right).
\]

\noindent Therefore, we have

\[
\sum_{x\in S^{(i-1)}}q_i(x)=|Q_i|+L_i(\hat x,S^{(i-1)})=O_k\left(|Q_i|+\sqrt{\rho_i}\,|S^{(i-1)}|\right).
\]
Hence,
\[
\begin{aligned}
|S^{(i)}|
&=\sum_{x\in S^{(i-1)}}|S_i(x)|\\
&=O_k\left(
|S^{(i-1)}|
+\frac1{\rho_i}
\sum_{x\in S^{(i-1)}}q_i(x)
\right)\\
&=O_k\left(
|S^{(i-1)}|+\frac{|Q_i|}{\rho_i}
\right).
\end{aligned}
\]
Iterating over \(i=1,\ldots,k\), and using
\(|S^{(0)}|=|S'_r|=O_k(N/r)\), we obtain
\begin{equation}\label{eq:Srho}
|S_{\rho}| = |S^{(k)}|
=O_k\left(
\frac Nr+\sum_{i=1}^k\frac{|Q_i|}{\rho_i}
\right).
\end{equation}
Moreover, for any maximal antichain $S$, since every $Q_i$-vertex on the boundary of a region
corresponding to $S$ belongs to at least two regions,
its total multiplicity is at most twice its overcount.
Hence
\begin{equation}\label{eq:stage-three-boundary-mass}
\sum_{x\in S}\beta_i(x)
\le 2L_i(\hat x,S)
=O_k\left(
\frac{|Q_i|}{\sqrt{\rho_i}}
+\sqrt{\rho_i}|S|
\right).
\end{equation}

\medskip
\noindent
\emph{Stage 4.}
We now control the number of boundary vertices from the sets
\(Q_1,\ldots,Q_k\).  The analysis is similar to Stage 2.  As in Stage~3, we do this one set at a time.
Set \(U^{(0)}=S_{\rho}\). For \(i=1,\ldots,k\),
starting from each \(x\in U^{(i-1)}\), continue down every branch
until \(\beta_i(y)\le c_0\sqrt{\rho_i}\), and let \(U_i(x)\)
be the resulting set of nodes. Set
\[
U^{(i)}:=\bigcup_{x\in U^{(i-1)}}U_i(x),
\qquad S'_{\rho}:=U^{(k)}.
\]

Recall that every separator below \(S_{\rho}\) contains at most
\(O_k(\sqrt{\rho_i})\) vertices of \(Q_i\). Therefore, if
\(y_1,\ldots,y_a\) are the descendants obtained from a node
\(x\) after one block of \(s\) levels, with branches stopped
earlier when \(\beta_i\le c_0\sqrt{\rho_i}\), then
\begin{equation}\label{eq:stage-four-split}
\sum_{j=1}^a\beta_i(y_j)
\le\beta_i(x)+c_k\sqrt{\rho_i}.
\end{equation}
Moreover, if \(y_j\) survives the entire block, then one
of the separators on the path from \(x\) to \(y_j\) is a
\(\beta_i\)-balancing round. Thus
\begin{equation}\label{eq:stage-four-balance}
\beta_i(y_j)
\le\frac34\beta_i(x)+c_k\sqrt{\rho_i}.
\end{equation}
We may choose the
constant \(c_0=c_0(k)\) sufficiently large that $c_0/4>c_k+2^s+2.$  

\begin{claim}\label{claim:stage-four-boundary}
There are constants \(c_3,c_4>0\), depending only on \(k\),
such that for every descendant \(x\) of a node in
\(S_{\rho}\), the set \(U_i(x)\) of first descendants
\(y\) satisfying \(\beta_i(y)\le c_0\sqrt{\rho_i}\) satisfies
\[
|U_i(x)|
\le\max\left\{1,\,
\frac{\beta_i(x)}{c_3\sqrt{\rho_i}}-c_4
\right\}.
\]
\end{claim}

\begin{proof}
We proceed by induction on the depth of the subtree rooted at
\(x\). We may take \(c_3=1\) and \(c_4=c_k+2^s+2\).
If \(\beta_i(x)\le c_0\sqrt{\rho_i}\), then
\(U_i(x)=\{x\}\), and the claim is immediate. Suppose now
that \(\beta_i(x)>c_0\sqrt{\rho_i}\). Let
\(y_1,\ldots,y_a\) be the rootmost descendants \(y\) of \(x\)
such that either \(\beta_i(y)\le c_0\sqrt{\rho_i}\) or
\(\ell(y)-\ell(x)=s\). Clearly \(a\le2^s\). Relabel the
\(y_j\)'s so that
\[
|U_i(y_1)|\ge|U_i(y_2)|\ge\cdots\ge|U_i(y_a)|,
\]
and let $p =\bigl|\{j:|U_i(y_j)|>1\}\bigr|.$  By \eqref{eq:stage-four-split},
\[
\sum_{j=1}^a\beta_i(y_j)
\le\beta_i(x)+c_k\sqrt{\rho_i}.
\]
The proof falls into the following cases.

\medskip
\noindent\emph{Case 1.}
Suppose \(p=0\). Then \(|U_i(x)|\le2^s\). Since
\(\beta_i(x)>c_0\sqrt{\rho_i}\), we have
\[
|U_i(x)|\le2^s<c_0-c_4
<\frac{\beta_i(x)}{\sqrt{\rho_i}}-c_4.
\]

\medskip
\noindent\emph{Case 2.}
Suppose \(p=1\). Then
\[
|U_i(x)|=|U_i(y_1)|+(a-1)
\le|U_i(y_1)|+(2^s-1).
\]
Since \(y_1\) survives the entire block of \(s\) levels, $\beta_i(y_1)
\le\frac34\beta_i(x)+c_k\sqrt{\rho_i}.$  By the induction hypothesis,
\begin{align*}
|U_i(x)|
&\le\frac{\beta_i(y_1)}{\sqrt{\rho_i}}-c_4+(2^s-1)\\
&\le\frac{\beta_i(x)}{\sqrt{\rho_i}}
-\frac{\beta_i(x)}{4\sqrt{\rho_i}}
+c_k-c_4+(2^s-1)\\
&\le\frac{\beta_i(x)}{\sqrt{\rho_i}}
-\frac{c_0}{4}+c_k-c_4+(2^s-1)\\
&\le\frac{\beta_i(x)}{\sqrt{\rho_i}}-c_4.
\end{align*}

\medskip
\noindent\emph{Case 3.}
Suppose \(p\ge2\). Applying the induction hypothesis to
\(y_1,\ldots,y_p\), and using \eqref{eq:stage-four-split}, gives
\begin{align*}
|U_i(x)|
&=\sum_{j=1}^p|U_i(y_j)|+(a-p)\\
&\le\sum_{j=1}^p
\left(\frac{\beta_i(y_j)}{\sqrt{\rho_i}}-c_4\right)
+(2^s-p)\\
&\le\frac{\beta_i(x)}{\sqrt{\rho_i}}
+c_k-pc_4+(2^s-p)\\
&\le\frac{\beta_i(x)}{\sqrt{\rho_i}}-c_4,
\end{align*}
since \(p\ge2\) and \(c_4=c_k+2^s+2\).
This completes the induction.
\end{proof}

\noindent Combining Claim~\ref{claim:stage-four-boundary} with
\eqref{eq:stage-three-boundary-mass}, applied to the maximal antichain \(U^{(i-1)}\), we have
\[
\begin{aligned}
|U^{(i)}|
&=\sum_{x\in U^{(i-1)}}|U_i(x)|\\
&=O_k\left(
|U^{(i-1)}|
+\frac1{\sqrt{\rho_i}}
\sum_{x\in U^{(i-1)}}\beta_i(x)
\right)\\
&=O_k\left(
|U^{(i-1)}|+\frac{|Q_i|}{\rho_i}
\right).
\end{aligned}
\]
Iterating for \(i=1,\ldots,k\) and using \eqref{eq:Srho},
we obtain
\[
|S'_{\rho}| =  |U^{(k)}|
=O_k\left(\frac Nr+
\sum_{i=1}^k\frac{|Q_i|}{\rho_i}\right).
\]
Let $\mathcal R = \{R_x: x\in S'_{\rho}\}$. Note that by inequalities \eqref{eq:stage-four-split}
and \eqref{eq:stage-four-balance}, and since $c_0>4c_k$, once $\beta_i(x) \le c_0 \sqrt{\rho_i}$ and $q_i(x)\le c_0 \rho_i$, every descendant $y$ of $x$ with $\ell(y)-\ell(x)=s$ satisfies
\[
\beta_i(y)\le \frac{3}{4}\beta_i(x)+c_k\sqrt{\rho_i } \le(\frac34 c_0+c_k) \sqrt{\rho_i} \le c_0 \sqrt{\rho_i}
\]
and every descendant $y$ of $x$ with $\ell(y)-\ell(x)<s$ satisfies
\[
\beta_i(y)\le \beta_i(x)+c_k\sqrt{\rho_i } \le( c_0+c_k) \sqrt{\rho_i}. 
\]
Thus, every descendant $y$ of $x$ must also satisfy that $\beta_i(y)\le ( c_0+c_k) \sqrt{\rho_i}$. Similarly, every descendant $y$ of $x$ must satisfy $\beta(y)\le (c_0+c_k)\sqrt{r}$ for all nodes $x$ with $\beta(x)\le c_0 \sqrt{r}$ and $n(x)\le c_0 r$. Therefore, each region $R \in \mathcal R$ has the desired properties and $|\mathcal R| = O_k\left(\frac Nr+
\sum_{i=1}^k\frac{|Q_i|}{\rho_i}\right).$
\end{proof}

\section{Cuttings, partitions, and spanning trees}\label{sec:cut}

In this section, we prove Theorem~\ref{thm:cutting},
which we restate here for convenience.

\begin{cuttingrepeat}
Let $\mathcal C$ be a collection of $n$ curves in the plane
with $X$ crossings. Then for every $1\leq k<n$, the plane
can be subdivided into $z=O(k+k^2X/n^2)$ closed connected
regions $\Delta_1,\ldots,\Delta_z$ with pairwise disjoint
interiors, such that each $\Delta_i$ intersects $\mathcal C$
with total nontrivial multiplicity at most $n/k$.
Moreover, each $\Delta_i$ has $O(1)$ complementary components.
If in addition $\mathcal C$ is in general position, then each $\Delta_i$
intersects $\mathcal C$ with total multiplicity at most $\max\{2,n/k\}$.
\end{cuttingrepeat}

\begin{proof} 

Without loss of generality, we may assume that no endpoint
of a curve lies on another curve. Indeed, we may slightly
extend the curves beyond such endpoints, turning these
incidences into proper crossings without introducing any
new intersection points. Any subdivision satisfying the
conclusion for the modified arrangement also satisfies it
for the original arrangement of curves.

We construct a plane multigraph $G$ from the
arrangement of $\mathcal C$ as follows. Place a vertex at
every crossing point and every endpoint of a
curve in $\mathcal C$. For each crossing point $p$, let $|p|$
denote the number of curves passing through $p$. If $|p|\geq 3$,
choose a sufficiently small neighborhood of $p$ and draw $|p|$
nested circles, each intersecting every curve through $p$ in
exactly two points. Place a vertex at each such intersection.
See Figure~\ref{fig:nest}.
\begin{figure}[t]
    \centering
    \includegraphics[scale=.35]{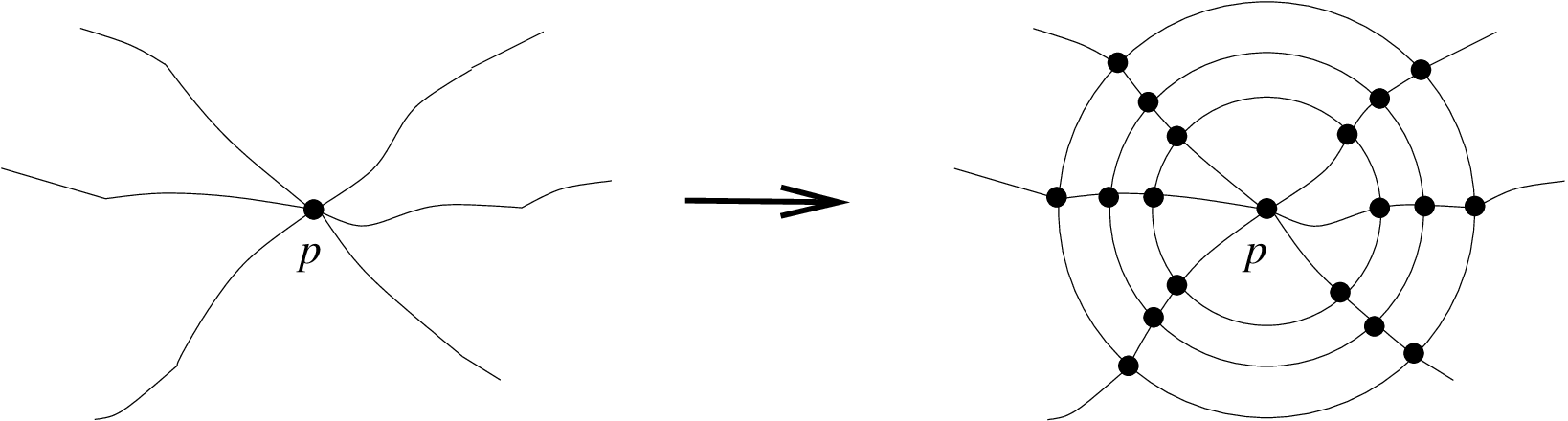}
    \caption{The local modification near a crossing point $p$.}
    \label{fig:nest}
\end{figure}
For each $\gamma\in\mathcal C$, place an additional vertex
$v_\gamma$ on $\gamma$, away from all crossing points and their
neighborhoods. Having constructed the vertices, we join
consecutive vertices along the curves of $\mathcal C$ and
the nested circles.
We then connect the components by adding edges without
introducing crossings, and add an enclosing triangle as
the outer face. Finally, we add edges inside faces so
that every face has size at most three. Let $N$ denote
the number of vertices of the resulting
plane multigraph $G$. Since $G$ is connected, has $N\geq 3$
vertices, and every face has size at most three, it is
2-connected.

The construction at each crossing point $p$ with
$|p|\geq 3$ introduces $2|p|^2$ vertices.  Hence
we have
\[
\sum_p\binom{|p|}{2}\leq X.
\]
As $|p|^2\leq 4\binom{|p|}{2}$ for $|p|\geq 2$,
the resulting multigraph has
$N=O(n+X)$ vertices.  

Let $Q=\{v_\gamma:\gamma\in\mathcal C\}$. Set
$r=\left(\frac{n}{c_1k}\right)^2$ and
$\rho=\frac{n}{c_1k}$, where $c_1$ is a sufficiently large
constant.
We first assume that $n/k$ is sufficiently large so that
Theorem~\ref{main} applies with parameter $r$.
By Theorem~\ref{main}, there is a division $\mathcal R$
of $G$ such that
\[
|\mathcal R|
=O\left(\frac Nr+\frac{|Q|}{\rho}\right)
=O\left(k+\frac{k^2X}{n^2}\right),
\]
and every region $R\in\mathcal R$ satisfies $|V(R)| = O(r)$,
$|b(R)|=O(\sqrt r)$,
$|Q\cap V(R)|=O(\rho)$, 
and has $O(1)$ holes.

We use the division constructed in the proof of
Theorem~\ref{main}, which partitions the faces of $G$
among the regions. If a face belongs to both children
at some split, then the separating cycle must be its
boundary. In this case, the child on the side containing
this face consists only of its boundary edges and may
be discarded. Thus, we may assume that every face of
$G$ is a face of exactly one region.

For each $R\in\mathcal R$, let $\Delta_R$ be the union of
the embedded graph $R$ and the closures of all faces of
$G$ that are also faces of $R$. Since $R$ is connected,
$\Delta_R$ is closed and connected. Moreover, these regions
have pairwise disjoint interiors and together cover the
plane. Every complementary component of $\Delta_R$ is a
hole of $R$. Hence, $\Delta_R$ has $O(1)$ complementary
components.

We now bound the total nontrivial intersection multiplicity of
$\mathcal C$ with $\Delta_R$.
Each curve $\gamma\in\mathcal C$ that lies entirely in
$\Delta_R$ contributes one to this count
and satisfies $v_\gamma\in Q\cap V(R)$.
For every other curve $\gamma$, each nontrivial connected component
of $\gamma\cap\Delta_R$ is an arc
containing a boundary vertex of $R$.
Let us consider all such arcs in $\Delta_R$
generated by $\mathcal C$. We \emph{charge} each such arc
to one of these vertices, chosen arbitrarily. Thus, it
suffices to bound the total charge on the boundary
vertices of $R$.  Every boundary vertex that is not an original
crossing point of multiplicity at least three
lies on at most two curves of $\mathcal C$.
Hence, each such vertex receives at most four
charges, and these vertices account for at most
$4|b(R)|$ charges.

Now consider a boundary vertex $p$ with $|p|\geq 3$.
Let $a_p$ denote the number of arcs charged to $p$,
and let $b_p$ be the number of boundary vertices of $R$
on the nested circles around $p$. Since each curve
through $p$ has two incident arcs, we have
$a_p\leq 2|p|$. We now consider the following cases.

\medskip
\noindent\emph{Case 1.} Suppose that $a_p\leq 4b_p$.
Then, summing over all such boundary vertices $p$ of
$R$, we have
\[
\sum_p a_p\leq 4\sum_p b_p\leq 4|b(R)|.
\]

\medskip
\noindent\emph{Case 2.} Suppose there is a boundary
vertex $p$ with $|p|\geq 3$ and $a_p>4b_p$.
Since $a_p\leq 2|p|$, we have $b_p<|p|/2$.
Hence, at least $|p|/2$ nested circles around $p$
contain no boundary vertices of $R$.
Each such circle lies entirely in
$\operatorname{int}(\Delta_R)$ or outside $\Delta_R$.
Suppose that one of these circles lies outside
$\Delta_R$, then each charged arc at $p$ must
meet a boundary vertex of $R$ before reaching
this circle. Since the set of all such arcs behave like pseudo-segments in a small enough neighborhood of $p$, these vertices are distinct 
and
lie on the nested circles around $p$, giving
$a_p\leq b_p$, a contradiction.

Hence, more than $|p|/2$ nested circles lie entirely in
$\operatorname{int}(\Delta_R)$, contributing at least
$|p|^2$ vertices to $R$, and these nested circles
enclose a hole of $R$.
Since $|p|^2\leq |V(R)|=O(r)$, we have
$a_p\leq 2|p|=O(\sqrt r)$.
Moreover, the number of such points $p$ is at most
$h(R)=O(1)$, since the corresponding hole is completely
contained inside the nested circles generated by $p$.
Thus, summing over all such boundary vertices $p$
of $R$ in this case, we have
\[
\sum_p a_p\leq h(R)\cdot O(\sqrt r)=O(\sqrt r).
\]

\noindent
Combining all the cases above and taking $c_1$
sufficiently large, the total nontrivial intersection
multiplicity between $\Delta_R$
and $\mathcal C$ is at most
\[
|Q\cap V(R)|+8|b(R)|+O(\sqrt r)
=O(\rho+\sqrt r)
\leq\frac nk.
\]

If $\mathcal C$ is in general position, we also charge
each connected component consisting of a single point
to the corresponding boundary vertex of $R$. Since every
vertex lies on at most two curves in $\mathcal C$, the
total multiplicity of $\mathcal C$ with $\Delta_R$ is at most
\[
|Q\cap V(R)|+4|b(R)|
=O(\rho+\sqrt r)
\leq \frac{n}{k}.
\]

If $n/k$ is bounded by an absolute constant,
we instead construct a planar triangulated graph $G'$ from the arrangement of $\mathcal C$ as follows. Place a vertex at every crossing point and endpoint of a curve in $\mathcal C$. Place an extra vertex between each pair of consecutive crossing points along a curve in $\mathcal C$ and then add edges inside faces so that $G'$ is simple, connected, and all faces has size $3$. The total number of vertices in the resulting triangulation is $O(n+\sum_{p}|p|)=O(n+X)$. By Euler's formula, there are $O(n+X)=O(k+\frac{k^2X}{n^2})$ triangular faces in total. By applying a homeomorphism, we may assume those triangular faces
are actual triangles. We further barycentrically subdivide each triangle into six small triangles. The closure of each such small triangle intersects $\mathcal C$ with total nontrivial multiplicity at most one and total multiplicity at most two if $\mathcal C$ is in general position, giving the desired subdivision.
\end{proof}

\subsection{Cuttings with prescribed point sets}

In this subsection, we strengthen our cutting lemma by simultaneously controlling the number of points from several prescribed point sets in each region.

\begin{theorem} Let $\mathcal C$ be a collection of $n$ curves in the plane with $X$ crossings. Let $P_1,\ldots,P_{\ell}$ be point sets in the plane with $|P_j|=m_j$. Then for every $1\leq k<n$ and $1\leq \rho_j\leq m_j$ for all $j$, the plane can be subdivided into $z=O_{\ell}\left(k+\frac{k^2X}{n^2} +\sum_{j=1}^{\ell}\frac{m_j}{\rho_j}\right)$ closed connected regions $\Delta_1,\ldots,\Delta_z$ with pairwise disjoint interiors, such that $|P_j\cap\Delta_i|=O_{\ell}(\rho_j)$ for all $i,j$ and each $\Delta_i$ intersects $\mathcal C$ with total nontrivial multiplicity at most $n/k$. Moreover, each $\Delta_i$ has $O_{\ell}(1)$ complementary components. If in addition $\mathcal C$ is in general position, then each $\Delta_i$ intersects $\mathcal C$ with total multiplicity at most $\max\{2,n/k\}$. \end{theorem}

\begin{proof}
Without loss of generality, we may assume that no endpoint
of a curve lies on another curve. Indeed, we may slightly
extend the curves beyond such endpoints, turning these
incidences into proper crossings without introducing any
new intersection points. Any subdivision satisfying the
conclusion for the modified arrangement also satisfies it
for the original arrangement of curves. 

Set $\rho=\frac{n}{c_1k}$, where $c_1$ is a sufficiently large
constant depending on $\ell$ to be determined later. We shall first assume that $n/k$ is large enough so that $\rho\ge 1$. Let $M_j=\lceil \rho_j/\rho^2\rceil$.  We construct a plane multigraph $G$ from the arrangement of $\mathcal C$ as in the proof of Theorem~\ref{thm:cutting},
with the following modifications. We draw $|p|$ nested circles around every crossing point $p$ with $|p|\geq 2$,
choosing the neighborhoods sufficiently small so that
they contain no point of $\bigcup_{j=1}^{\ell} P_j$ other
than possibly $p$.  We choose the vertices $v_\gamma$ outside $\bigcup_{j=1}^{\ell} P_j$. At this stage, the only points of $P_j$ that are vertices of $G$ are those that coincide with crossing points or endpoints of curves in $\mathcal C$. We introduce additional vertices from the sets $P_1,\ldots,P_\ell$ as follows. For each $j$, we order the points of $P_j$ lying in each open subarc between consecutive vertices along a curve and place an additional vertex at every $M_j$-th point along this sequence. We also place a vertex at every point of $P_j$ not lying on any curve in $\mathcal C$. Having constructed the vertices, we define the edges by joining consecutive vertices along the curves of $\mathcal C$ and the nested circles. We then connect the components, add an enclosing triangle, and triangulate the resulting plane multigraph as before.

Let $E\subseteq E(G)$ be the set of edges joining consecutive vertices along the curves in $\mathcal C$. Let $Q_j$ be the set of vertices corresponding to points from $P_j$. By construction, the interior of every edge in $E$ contains at most $M_j-1$ points from $P_j$. Since each additional vertex introduced from the sets $P_1,\ldots,P_\ell$ along the curves lies on exactly one curve in $\mathcal C$, the total number of such vertices is at most $\sum_j m_j/M_j$.  Let $P$ be the set of vertices lying on at least one curve in $\mathcal C$. The construction at each crossing point $p$ with
$|p|\geq 2$ introduces $2|p|^2$ vertices.  Hence
we have
\[
\sum_p\binom{|p|}{2}\leq X.
\]
As $|p|^2\leq 4\binom{|p|}{2}$ for $|p|\geq 2$, we have that $|P|=O(n+X+\sum_{j}m_j/M_j)$. Let $Q=\{v_\gamma:\gamma\in\mathcal C\}$. Then $|Q|=n$ and $|Q_j|\le m_j$ for all $j$. 

Applying Theorem~\ref{main} with $r=|V(G)|$ and prescribed vertex sets $P,Q,Q_1,\ldots,Q_\ell$, with corresponding parameters $\rho^2,\rho,\rho_1,\ldots,\rho_\ell$, respectively, we obtain a division $\mathcal R$ of $G$ such that
\[ |\mathcal R| =O_{\ell}\left(\frac{|P|}{\rho^2} +\frac{|Q|}{\rho} +\sum_{j=1}^{\ell}\frac{|Q_j|}{\rho_j}\right) =O_{\ell}\left(k+\frac{k^2X}{n^2} +\sum_{j=1}^{\ell}\frac{m_j}{\rho_j}\right), \]
and every region $R\in\mathcal R$ satisfies $|V(R)\cap P| = O_{\ell}(\rho^2)$,
$|b(R)\cap P|=O_{\ell}(\rho)$,
$|V(R)\cap Q|=O_{\ell}(\rho)$, 
$|V(R)\cap Q_j|=O_{\ell}(\rho_j)$
and has $O_{\ell}(1)$ holes.

For each $R\in\mathcal R$, we define $\Delta_R$ as in the proof of Theorem~\ref{thm:cutting}. As before, the regions $\Delta_R$ are closed and connected, have pairwise disjoint interiors, cover the plane, and each has $O_{\ell}(1)$ complementary components.

We first bound the number of points from $P_j$ in each $\Delta_R$. Since $|V(R)\cap Q_j|=O_{\ell}(\rho_j)$, it remains to bound the number of points in $P_j\cap\Delta_R$ that do not correspond to vertices of $G$. Each such point lies in the interior of an edge in $E\cap E(R)$. Let $R'$ be the subgraph of $R$ generated by edges in $E\cap E(R)$, then $R'$ is a planar simple graph.  Indeed, otherwise if a pair of vertices $u,v$ share at least two edges in $E$, then the two curves containing those edges as subarcs cross at the points corresponding $u,v$, but then an edge joining $u,v$ is forbidden by the nested circles at $u$. Since $|V(R')|\le |V(R)\cap P|=O_{\ell}( \rho^2)$, $|E(R')|=O_{\ell}(\rho^2)$ by Euler's formula. Hence, the number of points from $P_j$ lying in $\Delta_R$ is at most $O_{\ell}(\rho_j+(M_j-1)\rho^2)=O_{\ell}(\rho_j)$.

We now bound the total nontrivial intersection multiplicity of $\mathcal C$ with $\Delta_R$. As in the proof of Theorem~\ref{thm:cutting}, each curve lying entirely in $\Delta_R$ is accounted for by a vertex in $Q\cap V(R)$, and each nontrivial component of any other curve intersecting $\Delta_R$ is charged to an endpoint in $b(R)\cap P$ at which the curve leaves $\Delta_R$. Since every vertex on the nested circles belongs to $P$ and no additional vertices were placed on the curves within these circles, the charging argument in the proof of Theorem~\ref{thm:cutting} applies with $|b(R)\cap P|$ and $|V(R)\cap P|$ in place of $|b(R)|$ and $|V(R)|$, respectively. Thus, the total nontrivial intersection multiplicity is at most \[ O_{\ell}\left(|Q\cap V(R)|+|b(R)\cap P| +\sqrt{|V(R)\cap P|}\right) =O_{\ell}(\rho)\leq\frac{n}{k}, \] provided that $c_1$ is a sufficiently large constant that depends on $\ell$. If $\mathcal C$ is in general position, then every vertex lies on at most two curves in $\mathcal C$. As before, the total intersection multiplicity is at most \[ |Q\cap V(R)|+4|b(R)\cap P| =O_{\ell}(\rho)\leq\frac{n}{k}. \]

If $n/k< c_1$,
we instead construct a planar triangulated graph $G'$ from the arrangement of $\mathcal C$ as follows. Place a vertex at every crossing point and endpoint of a curve in $\mathcal C$. Place an extra vertex between each pair of consecutive crossing points along a curve in $\mathcal C$ and then add edges inside faces so that $G'$ is simple, connected, and all faces has size $3$. The total number of vertices in the resulting triangulation is $O(n+\sum_{p}|p|)=O(n+X)$. By Euler's formula, there are $O(n+X)=O_{\ell}(k+\frac{k^2X}{n^2})$ triangular faces in total. By applying a homeomorphism, we may assume those triangular faces are actual triangles. We further barycentrically subdivide each triangle into six small triangles and then greedily subdivide these small triangles by parallel lines, introducing $O_{\ell}(\sum_j m_j/\rho_j)$ additional regions, so that each final region is a closed topological disc and contains $O_{\ell}(\rho_j)$ points from $P_j$ for all $j$. Each resulting region $\Delta_i$ intersects $\mathcal C$ with total nontrivial multiplicity at most one, and total multiplicity at most two if $\mathcal C$ is in general position. Since the number of such regions is $O_{\ell}(k+k^2X/n^2+\sum_j m_j/\rho_j)$, we obtain the desired subdivision.
\end{proof}

\subsection{Partitions with low crossing numbers}

While cuttings control the number of curves
intersecting each region, in many applications
one seeks a partition of a point set such that
each curve intersects only a small number of
regions. Building on earlier work of Welzl \cite{Welzl88},
Matou\v{s}ek~\cite{MatousekPartition} established a
theorem on \emph{simplicial partitions}, showing
that every set of $m$ points in the plane can be
partitioned into $O(k^2)$ subsets, each of size
$O(m/k^2)$ and contained in a triangle, such that
every line crosses at most $O(k)$ of these triangles.
Using our cutting lemma, we establish the following
analogue for points and $t$-intersecting curves.

\begin{theorem}\label{thm:partitioning}
Let $P$ be a set of $m$ points in the plane,
and let $\mathcal C$ be a collection of $n$
$t$-intersecting curves such that $P\cup\mathcal C$
is in general position. Let $k\geq 1$ be an integer.
Then there exist $k^2$ open topological disks
$\Delta_1,\ldots,\Delta_{k^2}$ covering $P$ such that
\[
\left\lfloor\frac{m}{k^2}\right\rfloor
\leq |\Delta_i\cap P|
\leq
\left\lceil\frac{m}{k^2}\right\rceil
\]
for all $i$, and every curve in $\mathcal C$
intersects at most $O_t(k+\log n)$ of these disks.
\end{theorem}

\medskip

First, we establish the following lemma.

\begin{lemma}\label{lem:weighted}
Let $P$ be an $m$-element point set and let $\mathcal C$ be a collection of $n$ $t$-intersecting curves in the plane such that $P\cup \mathcal C$ is in general position. Let $w:\mathcal C \rightarrow \mathbb R_{\geq 0}$ be a weight function with total weight $W$. Then for every integer $1\leq m'\leq m$, there exists an open topological disk $U$ in the plane such that $|U\cap P|=m'$ and
\begin{equation}\label{eq:weighted}
\sum_{\substack{\gamma \in \mathcal C\\ \gamma \cap U \neq \emptyset}} w(\gamma)
=O_t\left(\sqrt{\frac{m'}{m}}W\right).
\end{equation}
\end{lemma}

\begin{proof}
By a standard limiting argument, it suffices to consider
rational weights. Multiplying all weights by a common
denominator, we may assume that all weights $w(\gamma)$
are non-negative integers.

We construct a family of curves $\mathcal C'$ from $\mathcal C$ as follows.  For each $\gamma \in \mathcal C$, replace $\gamma$ by $w(\gamma)$ nested closed curves with each one of them enclosing a sufficiently small open neighborhood of $\gamma$, avoiding all points in $P$ and the crossing points between two curves in $\mathcal C$.  Hence, the resulting family $\mathcal C'$ is $4t$-intersecting, $P\cup \mathcal C'$ is in general position, and $|\mathcal C'|=W$. 

Set $k=\lfloor c_t\sqrt{m/m'}\rfloor$, where $c_t>0$ is a sufficiently small constant. We may assume that $k\geq 1$, since otherwise the
desired bound is trivial.  Moreover, by scaling the weights
if necessary, we may also assume that $k < W$.  By applying Theorem~\ref{thm:cutting} to $\mathcal C'$
with parameter $k$, we obtain a subdivision of the plane
into $O_t(k^2)$ closed connected regions, each intersecting
at most $O_t(W/k)$ curves from $\mathcal C'$.  We enlarge each such closed connected region to a small open neighborhood of itself while maintaining the property that each resulting open connected region is intersected by at most $O_t(W/k)$ curves. Those open connected regions cover all points from $P$. By the pigeonhole principle, one of these open connected regions $U'$ contains at least $\Omega_t(m/k^2)=\Omega_t(m'/c_t^2)$ many points from $P$. We now set $c_t$ small enough such that $U'$ contains at least $m'$ points from $P$. Let $U\subseteq U'$ be a sufficiently small open neighborhood
of a spanning tree on $m'$ points of $P$ contained in $U'$.  Then the number of curves in $\mathcal C'$ intersecting $U$ is at most $O_t(W/k)$. Now suppose $\gamma\cap U\neq\emptyset$. Since $U$ contains a
point of $P$, there is an arc in $U$ joining a point of $P$
to a point on $\gamma$. By construction, this arc must
intersect all $w(\gamma)$ curves in $\mathcal C'$
corresponding to $\gamma$. Therefore,
\[
\sum_{\substack{\gamma\in\mathcal C\\\gamma\cap U\neq\emptyset}}w(\gamma)
\leq \sum_{\substack{\gamma'\in\mathcal C'\\\gamma'\cap U\neq\emptyset}}1
=O_t(W/k)=O_t\left(\sqrt{\frac{m'}{m}}W\right).
\]
\end{proof}

\begin{proof}[Proof of Theorem~\ref{thm:partitioning}]
We may assume that $m\geq k^2$, since otherwise
the result is trivial.  Let $s_1\leq\cdots\leq s_{k^2}$ be integers summing to $m$
such that $\lfloor m/k^2\rfloor\leq s_i\leq
\lceil m/k^2\rceil$ for all $i$.  Set $P_1=P$, and let $w_1(\gamma)=1$ for all
$\gamma\in\mathcal C$. By Lemma~\ref{lem:weighted},
there exists an open topological disk $\Delta_1$
containing exactly $s_1$ points of $P_1$ such that
\[
\sum_{\substack{\gamma\in\mathcal C\\
\gamma\cap\Delta_1\neq\emptyset}}w_1(\gamma)
=O_t\left(\sqrt{\frac{s_1}{m}}n\right).
\]
We assign these $s_1$ points to $\Delta_1$ and set
$P_2=P_1\setminus\Delta_1$. We then define a new
weight function $w_2$ by doubling the weight of every
curve intersecting $\Delta_1$, leaving all other
weights unchanged.

Having constructed $\Delta_1,\ldots,\Delta_{i-1}$,
let $P_i$ be the set of unassigned points and $w_i$
the current weight function on $\mathcal C$.  By Lemma~\ref{lem:weighted}, there exists an open
topological disk containing exactly $s_i$ points
of $P_i$. By shrinking this disk if necessary,
we obtain an open topological disk $\Delta_i$
containing exactly $s_i$ points of $P$.  Moreover, by Lemma~\ref{lem:weighted},
\[
\sum_{\substack{\gamma\in\mathcal C\\
\gamma\cap\Delta_i\neq\emptyset}}w_i(\gamma)
\leq C_t\sqrt{\frac{s_i}{|P_i|}}
\sum_{\gamma\in\mathcal C}w_i(\gamma),
\]
where $C_t>0$ depends only on $t$. 
We then set $P_{i+1}=P_i\setminus\Delta_i$
and define $w_{i+1}$ by doubling the weight
of every curve intersecting $\Delta_i$,
leaving the other weights unchanged. As a result, we obtain $k^2$ open topological
disks $\Delta_1,\ldots,\Delta_{k^2}$ covering
$P$, such that each point of $P$ belongs to
exactly one disk and $|\Delta_i\cap P|=s_i$
for all $i$.  Let us remark that the disks are not necessarily disjoint.  Moreover, we have $|P_i|=\sum_{j=i}^{k^2}s_j\geq(k^2-i+1)s_i$.

Let $W_i$ be the total weight after the $i$-th step,
with $W_0=n$. By the definition of the weight function
and Lemma~\ref{lem:weighted}, we have
\[
W_{i+1}=W_i+\sum_{\substack{\gamma\in\mathcal C\\\gamma\cap\Delta_{i+1}\neq\emptyset}}w_{i+1}(\gamma)
\leq \left(1+C_t\sqrt{\frac{s_{i+1}}{|P_{i+1}|}}\right)W_i
\leq \left(1+\frac{C_t}{\sqrt{k^2-i}}\right)W_i,
\]
where $C_t>0$ is a constant depending only on $t$.  Hence,
\begin{align*}
W_{k^2}
&\leq W_0 \prod_{i=0}^{k^2-1}
\left(1+C_t\sqrt{\frac{1}{k^2-i}}\right)\\
&\leq n\exp\left(C_t\sum_{j=1}^{k^2}j^{-1/2}\right)\\
&\leq n\exp(2C_tk).
\end{align*}
For every curve $\gamma\in\mathcal C$, its weight is
doubled whenever it intersects a disk $\Delta_i$.
Therefore, each curve intersects at most
\[
\log_2 W_{k^2}=O_t(k+\log n)
\]
disks from $\Delta_1,\ldots,\Delta_{k^2}$.
\end{proof}

\subsection{Low-crossing spanning trees}

Another classical problem in geometric range searching
is to construct spanning trees with low crossing numbers.
Chazelle and Welzl~\cite{ChazelleWelzl} showed that every
set of $m$ points in the plane admits a straight-line
spanning tree such that every line avoiding the point
set intersects at most $O(\sqrt m)$ edges.
Matou\v{s}ek~\cite{MatousekTree} gave efficient algorithms
for constructing such trees. See also~\cite{KaplanMatousekSharir}
for a proof using polynomial partitioning.
Using Lemma~\ref{lem:weighted} again, we establish the
following analogue for points and $t$-intersecting curves, extending the classical result for points and lines.

\begin{theorem}\label{thm:treecurve}
Let $\mathcal C$ be a collection of $n$ $t$-intersecting
curves in the plane, and let $P$ be a set of $m$ points
such that $P\cup\mathcal C$ is in general position.
Then there exists a spanning tree on $P$, whose edges
are drawn as Jordan arcs in the plane, such that every
curve in $\mathcal C$ intersects at most
$O_t(\sqrt m+\log n)$ edges of the tree.  
\end{theorem}

\begin{proof}
The proof is similar to that of Theorem~\ref{thm:partitioning}.
We may assume that $m\geq 2$ and $n\geq 1$.
Set $P_1=P$, and let $w_1(\gamma)=1$ for all
$\gamma\in\mathcal C$. By Lemma~\ref{lem:weighted}
with $m'=2$, there exists an open topological disk
$U_1$ containing exactly two points $u_1,v_1$
of $P_1$ such that
\[
\sum_{\substack{\gamma\in\mathcal C\\
\gamma\cap U_1\neq\emptyset}}w_1(\gamma)
\leq C_t\frac{n}{\sqrt m},
\]
where $C_t>0$ is a constant depending only on $t$.
Choose a Jordan arc $e_1\subset U_1$ joining
$u_1$ and $v_1$ and avoiding all other points of $P$.
We then set $P_2=P_1\setminus\{v_1\}$ and define
$w_2$ by doubling the weight of every curve
intersecting $e_1$, leaving all other weights unchanged.

Having constructed $e_1,\ldots,e_{i-1}$,
let $P_i$ be the set of remaining points and $w_i$
the current weight function on $\mathcal C$.
Note that $|P_i|=m-i+1$.
By Lemma~\ref{lem:weighted} with $m'=2$,
there exists an open topological disk $U_i$
containing exactly two points $u_i,v_i$ of $P_i$.
Choose a Jordan arc $e_i\subset U_i$ joining
$u_i$ and $v_i$ and avoiding all other points of $P$.
Moreover, by Lemma~\ref{lem:weighted},
\[
\sum_{\substack{\gamma\in\mathcal C\\
\gamma\cap e_i\neq\emptyset}}w_i(\gamma)
\leq \frac{C_t}{\sqrt{m-i+1}}
\sum_{\gamma\in\mathcal C}w_i(\gamma).
\]
We then set $P_{i+1}=P_i\setminus\{v_i\}$
and define $w_{i+1}$ by doubling the weight
of every curve intersecting $e_i$, leaving
all other weights unchanged.

After $m-1$ steps, only one point remains.
Notice that at each step, every connected component
of the previously constructed forest contains
exactly one remaining point. Hence, each new edge
joins two different components, and the resulting
graph $H$ is a spanning tree on $P$, whose edges
are Jordan arcs.

Let $W_i$ be the total weight after the $i$-th
step, with $W_0=n$. By the construction above,
\[
W_i=W_{i-1}+
\sum_{\substack{\gamma\in\mathcal C\\
\gamma\cap e_i\neq\emptyset}}w_i(\gamma)
\leq\left(1+\frac{C_t}{\sqrt{m-i+1}}\right)W_{i-1}.
\]
Hence,

\[
W_{m-1}\leq W_0\prod_{i=1}^{m-1}\left(1+\frac{C_t}{\sqrt{m-i+1}}\right)
\leq n\exp\left(C_t\sum_{j=2}^{m}j^{-1/2}\right)
\leq n\exp(2C_t\sqrt m).
\]

For every curve $\gamma\in\mathcal C$, its weight
is doubled whenever it intersects an edge of $H$.
Therefore, every curve $\gamma\in\mathcal C$
intersects at most
$\log_2 W_{m-1}=O_t(\sqrt m+\log n)$
edges of $H$.
\end{proof}

\begin{corollary}
Let $P$ be a set of $m$ points in the plane. Then there exists a spanning tree on $P$, whose edges are drawn as segments in the plane, such that every line in the plane avoiding $P$ intersects at most $O(\sqrt{m})$ many edges of the tree. 
\end{corollary}
\begin{proof}
Note that for any line $\ell$ in the plane avoiding $P$, a segment connecting the two points $u,v\in P$ intersects $\ell$ if and only if $\ell$ separates $u,v$ on its two sides. Hence, every pair of lines separating the same subsets of $P$ will induce the same number of intersections with the edges of the output tree. Since the number of subsets of $P$ separable by lines is $O(m^2)$, it suffices to prove that every line in a family of $O(m^2)$ lines avoiding $P$ intersects at most $O(\sqrt{m})$ many edges of the tree. Applying Theorem~\ref{thm:treecurve} to this point set $P$ and the family of $O(m^2)$ lines yields a spanning tree on $P$ whose edges are drawn as Jordan arcs in the plane. Replacing each such Jordan arc by the straight-line
segment joining its endpoints can only decrease
the number of edges intersected by any line avoiding
$P$. This finishes the proof. 
\end{proof}

\section{A generalized crossing lemma}\label{sec:crossing}

In this section, we prove the following generalized crossing lemma, which implies Theorem~\ref{thm:crossingintro} for $c = C/6$ by setting $\varepsilon=1/3$.

\begin{theorem}\label{thm:crossing}
There exists an absolute constant $C>0$ such that
the following holds. Let $G$ be a loopless multigraph
with $n$ vertices and $e\ge 1$ edges. Suppose that
for some integer $2\le k\le n$ and $0<\varepsilon<1$,
every subgraph $H\subseteq G$ with
$1\le v(H)\le k$ satisfies $e(H)\le (1-\varepsilon)\frac{e}{n}v(H).$  Then
\begin{equation}\label{eq:crossing}
\cro(G) 
\ge \left(C\frac{\varepsilon^2 k}{1-\varepsilon} - 1\right)
\frac{e^2}{n}.
\end{equation}
 
\end{theorem}

\begin{proof}
By applying the hypothesis to a subgraph consisting of
a single edge, we have
$1\le 2(1-\varepsilon)e/n$, and hence $e>n/2$.
We may also assume that $n$ is sufficiently large,
since otherwise the theorem holds trivially by
taking $C>0$ sufficiently small.  

We start by proving the following weaker version of \eqref{eq:crossing}:
\begin{equation}\label{eq:weakcrossing}
\cro(G)+\frac{e^2}{n} \ge 4C\varepsilon^2k \frac{e^2}{n}. 
\end{equation}
Let $X=\cro(G)$ and draw $G$ in the plane in such a way that no three edges can share a point other than vertices of $G$ and there are exactly $X$ crossing points formed by the edges. We construct a graph $\tilde{G}$ as follows. We place a vertex at every vertex and crossing point of $G$. Join consecutive vertices along each edge of $G$ and add more edges inside faces so that the resulting graph $\tilde{G}$ is a connected planar multigraph with all faces having size at most $3$. Note that $\tilde{G}$ has $N=n+X$ vertices. 

Let $Q$ be the set of original $n$ vertices of $G$ in $\tilde{G}$. Let $\rho=c_0^{-1}k$ and $r=c^2_0 N\rho/n$ where $c_0>0$ is a sufficiently large absolute constant to be determined later.  If $k\le c_0$, then \eqref{eq:weakcrossing}
holds trivially by taking $C>0$ sufficiently small.
  Therefore, we may assume that $k > c_0$. We may also assume that $r= c_0kN/n \ge c_0$ is large enough for applying Theorem \ref{main}. By applying Theorem \ref{main} to $\tilde{G}$ with parameter $r$, we obtain a division $\mathcal R$ of $\tilde{G}$ such that
\[
|\mathcal R|
=O\left(\frac Nr+\frac{|Q|}{\rho}\right)
=O\left(\frac{n}{\rho}\right),
\]
and every region $R\in\mathcal R$ satisfies $|b(R)|=O(\sqrt r)$,
$|Q\cap V(R)|=O(\rho)=O(c^{-1}_0 k)$, and $|Q\cap b(R)|=O(\sqrt{\rho})$. We take $c_0$ large enough such that $|Q\cap V(R)|\le k$. 

Let $F$ be the set of original edges in $G$ whose representing Jordan arc contains a crossing vertex in its interior belonging to $b(R)$ for some region $R$. Since each crossing point lies on exactly $2$ original edges, we have that 
\[
|F|\le 2 \sum_{R \in \mathcal R} |b(R)|=O\left(\frac{n}{\rho}\sqrt{r}\right)=O\left(\frac{\sqrt{nN}}{\sqrt{\rho}}\right). 
\]
Delete all edges in $F$ from $G$ and call the resulting graph $G_0$. We identify each $R \in \mathcal R$ with the union of its corresponding Jordan arcs in the plane. For every remaining edge in $G_0$, we claim that its corresponding Jordan arc must be contained in one of the regions in $\mathcal R$. Indeed, suppose not.  Then the interior of the Jordan arc contains one point in $R$ and another point in $R'\setminus R$ for some distinct $R,R'\in \mathcal R$. Now trace along the Jordan arc from the second point to the first point till its first point of entry into $R$, which lies inside the interior of the Jordan arc and must correspond to a boundary vertex of $R$. Thus, this edge lies in $F$, contradiction. Therefore, by assigning each edge in $G_0$ to one of the regions containing it, we obtain a decomposition of $G_0$ into edge-disjoint subgraphs $H_R$ for $R \in \mathcal R$, where $H_R$ is the edge-induced subgraph consisting of all edges assigned to $R$. Note that each $v(H_R)\le |Q \cap V(R)|\le k$ and thus $e(H_R)\le (1-\varepsilon)v(H_R)e/n$ by the hypothesis. Moreover, 
\[
\sum_{R \in \mathcal R} v(H_R)\le \sum_{R \in \mathcal R} |Q\cap V(R)|\le |Q|+\sum_{R \in \mathcal R} |Q\cap b(R)|\le n+c_1n/\sqrt{\rho}
\]
for some constant $c_1>0$.  Hence, for some constant $c_2>0$, 
\[
e\le |F|+\sum_{R \in \mathcal R} e(H_R) \le c_2 \frac{\sqrt{nN}}{\sqrt{\rho}}+ (1-\varepsilon)\frac{e}{n}\sum_{R \in \mathcal R} v(H_R)\le c_2 \frac{\sqrt{nN}}{\sqrt{\rho}}+ (1-\varepsilon)\frac{e}{n}( n+c_1n/\sqrt{\rho}). 
\]
Rearranging gives
\begin{equation}\label{eq:crossingineq}
\varepsilon e \le c_2 \frac{\sqrt{nN}}{\sqrt{\rho}}+ c_1(1-\varepsilon)\frac{e}{\sqrt{\rho}} \le c_2 \frac{\sqrt{nN}}{\sqrt{\rho}}+ c_1\frac{e}{\sqrt{\rho}}. 
\end{equation} 
Thus, by multiplying both sides of \eqref{eq:crossingineq} by $\sqrt{\rho}$ and then squaring both sides, we have
\[
\varepsilon^2 \rho e^2 
\le \left( c_2 \sqrt{n(n+X)}+ c_1 e \right) ^2
\le 2 c_2^2 n(n+X) + 2c_1^2 e^2
\le 2c^2_2 nX + (8c^2_2+2c^2_1)e^2, 
\]
where the last inequality follows from $e\ge n/2$.
Since $\rho=k/c_0$, taking $C> 0$ sufficiently small, we obtain
\[
4C\varepsilon^2 k\frac{e^2}{n}
\le \frac{2c_2^2}{8c_2^2+2c_1^2}X
+\frac{e^2}{n}
\le X+\frac{e^2}{n},
\]
which proves \eqref{eq:weakcrossing}.

Now take $k_0=\frac{k-1}{2(1-\varepsilon)}$ and $\varepsilon_0=\varepsilon/2$. We shall prove that $e(H_0)\le (1-\varepsilon_0)\frac{e}{n}v(H_0)$ for every subgraph $H_0\subseteq G$ with $1\leq v(H_0)\leq k_0$.  If $k_0<k$, then $1-\varepsilon>\frac{k-1}{2k}\ge\frac14,$ and \eqref{eq:crossing} follows directly from
\eqref{eq:weakcrossing}.  Hence, it suffices to assume $k_0\ge k$ and prove that $e(H_0)\le \frac12\frac{e}{n}v(H_0)$ for every subgraph $H_0\subseteq G$ with $k \leq v(H_0)\leq k_0$. Fix such a subgraph $H_0$, and let $H'\subseteq H_0$ be the subgraph generated by a uniformly random selection of $k$ vertices from $v(H_0)=s$. By linearity of expectation, we have
\[
\mathbb E[e(H')]=e(H_0)\frac{k(k-1)}{s(s-1)}.
\]
On the other hand, by the hypothesis, $e(H') \leq (1- \varepsilon)\frac{e}{n}k.$  Combining the two gives
\[
e(H_0) \le (1-\varepsilon)\frac{s-1}{k-1}\frac{e}{n}s
\le (1-\varepsilon)\frac{k_0}{k-1}\frac{e}{n}s
=\frac12 \frac{e}{n}s.
\]
Applying \eqref{eq:weakcrossing} with parameters
$k_0$ and $\varepsilon_0$ proves \eqref{eq:crossing},
after adjusting the absolute constant $C>0$.
\end{proof}

\section{Applications to incidence geometry}\label{reprove}

In this section, we use Theorem~\ref{main} to give
a new proof of Theorem~\ref{thm:pachsharir} and to
prove Theorem~\ref{thm:pseudosegmentcutting}.  We let $|p|$ denote the number of curves $\gamma \in \mathcal C$ through $p$ for all $p\in P$, and $|\gamma|$ to be the number of $p\in P$ lying on $\gamma$ for all $\gamma \in \mathcal C$. We will use the following elementary lemma.

\begin{lemma}\label{lem:kst}
Let $P$ be an $m$-element point set and let $\mathcal C$ be a collection of $n$ $t$-intersecting curves in the plane.  Then we have
\[
I(P,\mathcal{C})\leq \min\{ tn+\binom{m}{t+1}, m+t\binom{n}{2}\}. 
\]

\end{lemma}

\begin{proof}
If $|\gamma|\leq t$, then $\gamma$ contributes at most $t$ incidences to $I(P,\mathcal C)$. Now consider the curves $\gamma$ with $|\gamma|\geq t+1$. We fix a $t$-tuple of points $S_\gamma \subseteq P$ on $\gamma$ for each such curve $\gamma$ with $|\gamma|\geq t+1$. Then the number of incidences on $\gamma$ equals $t$ plus the number of $(t+1)$-tuples $S\subseteq P$ on $\gamma$ such that $S_\gamma \subseteq S$. Since any $(t+1)$-tuple $S\subseteq P$ determines a curve $\gamma\in \mathcal C$ uniquely if any, a $(t+1)$-tuple $S \subseteq P$ can contribute to an incidence at most once. We obtain that

\[
I(P,\mathcal{C})\leq tn+\binom{m}{t+1}. 
\]

On the other hand, 
\begin{align*}
I(P,\mathcal C) &= \sum_{p\in P} |p| \leq m+\sum_{p \in P} \binom{|p|}{2} \leq m+t\binom{n}{2}
\end{align*}

\end{proof}

We are now ready to prove Theorem~\ref{thm:pachsharir},
which we restate here for convenience.

\begin{pachsharirrepeat}[\cite{PachSharir}]
Let $P$ be an $m$-element point set and let $\mathcal C$ be a
collection of $n$ $t$-intersecting curves in the plane.
Then we have
\[
I(P,\mathcal{C})
=
O_t\left(
m^{\frac{t+1}{2t+1}}
n^{\frac{2t}{2t+1}}
+
m
+
n
\right).
\]
\end{pachsharirrepeat}

\begin{proof}
Let $P$ be a set of $m$ points in the plane
and let $\mathcal C$ be a $t$-intersecting
family of $n$ simple curves. We may assume
that $m,n\ge 1$. By Lemma~\ref{lem:kst}, if $m\leq n^{1/(t+1)}$, then 
\begin{equation}\label{eq:ps-small}
I(P,\mathcal C) \leq 
  tn+m^{t+1} \leq (t+1)n.
\end{equation}
Likewise, if $m \geq n^2/c_0$ where $c_0=c_0(t)\geq 1$ is a sufficiently large constant to be chosen later, then
\begin{equation}\label{eq:ps-large}
I(P,\mathcal C)\le m+tn^2\leq (c_0t+1)m.
\end{equation}
Hence, we may assume that $n^{1/(t+1)}
\le m\le n^2/c_0$. 

For each $n > 0$, we prove by strong induction on $m$ for $m\le n^2/c_0$ that
\begin{equation}\label{eq:ps-induction}
I(P,\mathcal C)
\le C
m^{\frac{t+1}{2t+1}}
n^{\frac{2t}{2t+1}}+(t+1)n,
\end{equation}
where $C=C(t)>0$ is a sufficiently large
constant.  The base case when $m\leq n^{1/(t+1)}$ is immediate by \eqref{eq:ps-small}. Suppose that
\eqref{eq:ps-induction} holds for all
$m'<m$.  

Let $P^*\subseteq P$ be the set of points $p$ such that $|p|\geq d=n\sqrt{8t}/\sqrt{m}\geq\sqrt{c_0 8t}\geq 2$ and $P_0=P \setminus P^*$. We claim that $|P^*|\leq m/4$. Indeed, 
\[
\frac{|P^*|d^2}{4} \leq \sum_{p\in P^*} \binom{|p|}{2} \leq t \binom{n}{2} \leq \frac{tn^2}{2}, 
\]
and thus 
\[
|P^*|\leq \frac{2tn^2}{d^2}=\frac{m}{4}. 
\]
By the induction hypothesis, 
\begin{align*}
I(P^*,\mathcal C)\leq C 
\left( \frac{m}{4} \right) ^{\frac{t+1}{2t+1}}
n^{\frac{2t}{2t+1}}+(t+1)n\leq \frac{C}{2} m^{\frac{t+1}{2t+1}}
n^{\frac{2t}{2t+1}}+(t+1)n. 
\end{align*} 
To finish the induction argument and hence the proof, we shall prove below that 
\[
I(P_0, \mathcal C) \leq \frac{C}{2} m^{\frac{t+1}{2t+1}}
n^{\frac{2t}{2t+1}}. 
\]

By placing extra points in the plane not lying on any of the curves, we may assume, without loss of generality, that $|P_0|=m$ and $|p|\leq d$ for all $p \in P_0$. Set $T=(n^2/m)^{\frac{1}{2t+1}}$ and $r=T^{2t+2}$.   By setting $c_0$ sufficiently large, we have that $c_0 \leq n^2/m \leq  r\leq n^2$ is sufficiently large and satisfies the condition of Theorem~\ref{main}.

We construct a triangulated planar graph $G$ from the arrangement
of $P_0\cup\mathcal C$ as follows.
We may assume that no three curves meet at a point outside $P_0$.
Place a vertex at every point of $P_0$, at every intersection
of two curves outside $P_0$, and at every endpoint of a curve.
Moreover, for each $\gamma\in\mathcal C$, place a vertex
$v_\gamma$ in the interior of $\gamma$ that is neither
a point of $P_0$ nor an intersection point.
Join consecutive vertices along each curve to obtain
a planar graph. We eliminate any parallel edges by
subdividing them as necessary, connect the components
by adding edges without introducing crossings, and
then triangulate the resulting graph.  Let $G$ denote the resulting triangulated planar graph,
which has $N=O_t(n^2)$ vertices.  Without loss of generality, we may assume that $N \geq n^2$, since otherwise we can add a sufficiently large number of vertices inside a single face, and then triangulate.

Let $Q_1=P_0$ and $Q_2=\{v_\gamma:\gamma\in\mathcal C\}.$  
Apply Theorem~\ref{main} to $G$ with
prescribed vertex sets $Q_1,Q_2$, and parameters $r= T^{2t+2}$, $\rho_1=T$, and $\rho_2=T^{t+1}$.   As a result, we obtain a division $\mathcal R$
such that

\[
|\mathcal R|
=O_t\left(\frac Nr+\frac{m}{\rho_1}+\frac n{\rho_2}\right)
=O_t\left(\frac{n^2}{T^{2t+2}}+\frac{m}{T}+\frac n{T^{t+1}}\right)
=O_t\left(\frac{m}{T}\right).
\]

\noindent Moreover, each region $R\in\mathcal R$ satisfies

\[
\begin{gathered}
|V(R)|=O_t(T^{2t+2}),\qquad |b(R)|=O_t(T^{t+1}),\qquad
|Q_1\cap V(R)|=O_t(T),\\
|Q_1\cap b(R)|=O_t(\sqrt{T}),\qquad
|Q_2\cap V(R)|=O_t(T^{t+1}).
\end{gathered}
\]

For each region $R\in\mathcal R$, let $P_R=Q_1 \cap V(R)$ and $\mathcal C_R=\{\gamma\in\mathcal C:\gamma\cap P_R\ne\emptyset\}$. Thus, $|P_R|=O_t(T)$ for all $R\in\mathcal R$. We claim that
\begin{equation}\label{eq:ps-curve}
|\mathcal C_R|=O_t(T^{t+1}). 
\end{equation}
To see this, note that the number of curves entirely trapped inside the region $R$ is bounded by $|Q_2\cap V(R)|=O_t(T^{t+1})$. All other curves in $\mathcal C_R$ must enter the region $R$ through at least one boundary vertex of $R$. Each vertex in $Q_1\cap b(R)$ contributes at most $d$ entrances, while every vertex in $b(R) \setminus Q_1$ has at most two curves through it and contributes at most $2$ entrances. Therefore, 
\[
|\mathcal C_R| =O_t(T^{t+1}+d\sqrt{T}+T^{t+1})=O_t(T^{t+1}). 
\]

Hence, using Lemma~\ref{lem:kst} for each $I(P_R,\mathcal C_R)$, we have
\begin{align*}
I(P_0,\mathcal C) &\leq \sum_{R \in \mathcal R} I(P_R, \mathcal C_R) \\
&\leq \sum_{R \in \mathcal R} O_t(|\mathcal C_R|+|P_R|^{t+1}) \\
&\leq \sum_{R \in \mathcal R} O_t(T^{t+1}) \\
&\leq O_t(\frac{m}{T} \cdot T^{t+1}) =O_t(m^{\frac{t+1}{2t+1}}n^{\frac{2t}{2t+1}}). 
\end{align*}
Choosing $C=C(t)$ large enough finishes the proof. 

\end{proof}

We now prove Theorem \ref{thm:pseudosegmentcutting}.  We restate it here for convenience.

\begin{pseudosegmentcuttingrepeat}
Let $\mathcal C$ be a collection of $n$
pseudo-circles or a collection of $n$
pseudo-parabolas, with $X$ crossings.
Then $\mathcal C$ can be cut into
$O(n+\sqrt{nX})$ pseudo-segments.
\end{pseudosegmentcuttingrepeat}

\begin{proof}

We may assume that $\mathcal C$ is in general position, meaning no three curves go through the same point. Let $\rho= X/n.$ We may assume that $\rho$ is sufficiently large, since otherwise we can cut each curve just before and after all its crossing points, yielding $O(n)$ pseudo-segments in total. By applying Theorem \ref{thm:cutting} to $\mathcal C$ with parameter $k=n^2/X$, the plane can be subdivided into $z=O(k+\frac{k^2X}{n^2})=O(n^2/X)$ closed, connected regions $\Delta_1,...,\Delta_z$ such that each $\Delta_i$ intersects at most $3n/k=3\rho$ curves from $\mathcal C$. Denote those curves by $\mathcal C_i$.

By Corollary 1.11 in \cite{JJMT25}, $\mathcal C_i$ can be cut into $O(\rho^{3/2})$ pseudo-segments. We perform this cutting for each region $\Delta_i$. After all cuttings, if a pair of original curves $\gamma,\gamma'\in \mathcal C$ intersects, then their intersection point lies in some $\Delta_i$ and thus they have been cut into pseudo-segments during cutting $\mathcal C_i$. Hence, the final number of pieces is at most 
\[
O\left(n+ \frac{n^2}{X} \rho^{3/2}\right)=O\left(\sqrt{nX}\right). 
\]
\end{proof}

\section{Concluding remarks}

\noindent\textbf{On Theorem \ref{thm:cutting}:} Given a collection of curves $\mathcal C$ in the plane, the plane can be subdivided into $12$ closed connected regions $\Delta_1,\ldots,\Delta_{12}$ with pairwise disjoint interiors, such that none of the curves in $\mathcal C$ intersects $\text{Int}(\Delta_i)$ and each $\Delta_i$ has exactly one complementary component, as follows. 

We place a vertex at every crossing point and endpoint of a curve in $\mathcal C$; we place an extra vertex
between each pair of consecutive crossing points along a curve in $\mathcal C$ and then add edges inside faces
so that the resulting graph $G$ is simple, connected, and all faces have size $3$. We construct $G_0$ by adding an extra vertex inside each triangular face of $G$ and joining that vertex to its three vertices. Then $G_0$ is also simple, connected, and all its faces have size $3$. Moreover, each triangular face of $G_0$ is incident to exactly one edge of $G$ and every edge of $G$ is incident to exactly two faces of $G_0$. 

By applying the $4$-color theorem to the triangular faces of $G_0$, we may partition those faces into $4$ sets $A_1,A_2,A_3,A_4$ such that no two faces in the same set share an edge in $G_0$. The edges of $G$ corresponding to faces in $A_i$ induce a planar subgraph of $G$ and can be partitioned into $3$ forests by Nash-Williams's theorem. Denote these three sets of edges by $B_{i,1},B_{i,2},B_{i,3}$. Now define the region $\Delta_{i,j}$ by extending $B_{i,j}$ to a tree in $G$, and then taking the union of the arcs corresponding to the edges in that tree and the topological closure of the faces in $A_i$ corresponding to edges in $B_{i,j}$. The number of complementary components of $\Delta_{i,j}$ equals the number of faces of the tree extending $B_{i,j}$, which is one. Hence, the regions $\Delta_{i,j}$ give the desired subdivision.

\medskip

\noindent\textbf{Open problems:} It would be interesting to determine whether the additional logarithmic term in our results on partitions and spanning trees with low crossing numbers can be removed. More precisely, can the crossing number bound in Theorem~\ref{thm:partitioning} be improved from $O_t(k+\log n)$ to $O_t(k)$, and in Theorem~\ref{thm:treecurve}, from $O_t(\sqrt m+\log n)$ to $O_t(\sqrt m)$?

\medskip

\noindent\textbf{Statement on AI use:} The main results and proof strategies presented in
this paper were developed by the authors in Spring
2026, without the use of AI tools. During the
preparation of the manuscript, ChatGPT was used
to assist with writing, grammar, checking for
errors, and simplifying the proof of
Lemma~\ref{lem:kms-recurrence} in the appendix.
ChatGPT also suggested the application to graphs
of large girth stated in
Corollary~\ref{thm:girthcrossing}, including the
observation that 4-regular graphs with girth
$\Omega(\log n)$ have crossing number
$\Omega(n\log n)$.

\newpage

\appendix
\section{Proof of the recurrence lemma}\label{app}

\begin{proof}[Proof of Lemma~\ref{lem:kms-recurrence}]
We follow the proof of Lemma 2 in \cite{KMS13}.
We may assume that $T_\tau$ is nonnegative, since
otherwise we can replace it by $\max\{T_\tau,0\}$.  We prove by induction on $m$ that, for $m>\tau$,
\[
T_\tau(m)\le
\delta\gamma\frac{m}{\tau^{1-\lambda}}
-\gamma m^\lambda,
\]
where $\gamma>1$ and $\delta>1$ are constants to
be determined. Note that the right-hand side is
nonnegative whenever $m\ge\tau$.

Set $\theta=7/8$, and choose $\eta>0$ sufficiently
small that $(1-\eta)\theta^{\lambda-1}>1.$  Define $
\varepsilon=(1-\eta)\theta^{\lambda-1}-1>0.$  Choose $\delta$ sufficiently large that
$\delta\eta\ge2$, and then choose $\gamma>1$
such that $\gamma>c'$ and $\gamma\varepsilon/2\ge c'$.  Finally, take $\tau$ sufficiently large that
\[
\frac34+\frac{c}{\sqrt{\tau}}\le\theta,
\qquad
\frac{\delta c}{\sqrt{\tau}}\le\frac{\varepsilon}{2}.
\]

Suppose $m>\tau$, and assume the induction hypothesis
holds for all smaller arguments. Fix admissible values
of $\alpha_1,\ldots,\alpha_a$. Since
$\alpha_j\le\theta<1$, we may apply the induction
hypothesis to each $\alpha_jm>\tau$.
Let $I=\{j:\alpha_jm>\tau\}$ and set $q=|I|.$  We show that
\[
c'm^\lambda+\sum_{j=1}^aT_\tau(\alpha_jm)
\le
\delta\gamma\frac{m}{\tau^{1-\lambda}}
-\gamma m^\lambda.
\]

\medskip
\noindent
\emph{Case 0: $q=0$.}
In this case $T_\tau(\alpha_jm)=0$ for every $j$,
so
\[
c'm^\lambda+\sum_{j=1}^aT_\tau(\alpha_jm)
=c'm^\lambda.
\]
Since $m>\tau$ and $\delta\ge2$, we have
\[
\delta\gamma\frac{m}{\tau^{1-\lambda}}
-\gamma m^\lambda
\ge\gamma(\delta-1)m^\lambda
\ge c'm^\lambda.
\]

\medskip
\noindent
\emph{Case 1: $q\ge1$.}
For $j\notin I$, we have $T_\tau(\alpha_jm)=0$.
By the induction hypothesis,
\[
\begin{aligned}
c'm^\lambda+\sum_{j=1}^aT_\tau(\alpha_jm)
&\le c'm^\lambda+
\sum_{j\in I}\left(
\delta\gamma\frac{\alpha_jm}{\tau^{1-\lambda}}
-\gamma\alpha_j^\lambda m^\lambda
\right)\\
&=c'm^\lambda+
\delta\gamma\frac{m}{\tau^{1-\lambda}}
\sum_{j\in I}\alpha_j
-\gamma m^\lambda\sum_{j\in I}\alpha_j^\lambda.
\end{aligned}
\]
Hence it suffices to show that
\begin{equation}\label{eq:kms-appendix}
\delta\gamma\left(\frac{m}{\tau}\right)^{1-\lambda}
\left(1-\sum_{j\in I}\alpha_j\right)
+\gamma\left(\sum_{j\in I}\alpha_j^\lambda-1\right)
\ge c'.
\end{equation}

\noindent First suppose that $\sum_{j\in I}\alpha_j\le1-\eta.$  Since $m>\tau$ and $\alpha_j\ge0$, the left-hand
side of \eqref{eq:kms-appendix} is at least
\[
\delta\gamma\eta-\gamma
=\gamma(\delta\eta-1)
\ge\gamma\ge c'.
\]

\noindent Therefore, we may assume that $\sum_{j\in I}\alpha_j>1-\eta.$  Since $\alpha_j\le\theta$ and $\lambda<1$,
we have $\alpha_j^\lambda\ge
\theta^{\lambda-1}\alpha_j$. It follows that
\[
\sum_{j\in I}\alpha_j^\lambda
\ge\theta^{\lambda-1}\sum_{j\in I}\alpha_j
>(1-\eta)\theta^{\lambda-1}
=1+\varepsilon.
\]
On the other hand, by assumption, $1-\sum_{j\in I}\alpha_j
\ge-\frac{c}{\sqrt m}.$  Since $\lambda\ge1/2$ and $m>\tau$, $\frac{m^{1/2-\lambda}}{\tau^{1-\lambda}}
\le\frac1{\sqrt{\tau}}.$  Therefore the left-hand side of
\eqref{eq:kms-appendix} is at least
\[
\gamma\varepsilon
-\delta\gamma c
\frac{m^{1/2-\lambda}}{\tau^{1-\lambda}}
\ge\gamma\left(
\varepsilon-\frac{\delta c}{\sqrt{\tau}}
\right)
\ge\frac{\gamma\varepsilon}{2}
\ge c'.
\]
This proves \eqref{eq:kms-appendix} and completes
the induction.
\end{proof}

\end{document}